\documentclass[11pt]{article}
\ifx\XeTeXrevision\undefined
\pdfoutput=1
\usepackage[utf8]{inputenc}
\usepackage[T1]{fontenc}
\fi
\usepackage[margin=1in]{geometry}
\usepackage{amsmath,amssymb,amsthm,mathtools}
\usepackage{graphicx,booktabs,enumitem,array}
\usepackage{needspace,placeins}
\usepackage[hidelinks]{hyperref}
\usepackage[numbers,sort&compress]{natbib}
\usepackage{authblk}
\newcommand{\BandBoxes}{127}
\newcommand{\BandHi}{0.70065}

\newcommand{\BandLo}{0.5873}
\newcommand{\BandMinThetaPair}{5.85\cdot 10^{-4}}
\newcommand{\BandRulePSubboxes}{99}
\newcommand{\BandWorstD}{-5.3\cdot 10^{-3}}
\newcommand{\BandWorstG}{-2.3\cdot 10^{-3}}
\newcommand{\BandWorstNegP}{-3.6\cdot 10^{-5}}
\newcommand{\CollDXiLo}{0.162}
\newcommand{\CollDZeroHi}{-0.0339}
\newcommand{\CollNu}{0.7005}
\newcommand{\CollXiBracketHi}{0.025200}
\newcommand{\CollXiBracketLo}{0.025180}
\newcommand{\CollXiSplit}{0.06}

\newcommand{\EdgeHighQ}{(0.837048, 0.837055)}

\newcommand{\EdgeLowQ}{(0.766279, 0.766356)}
\newcommand{\EdgeUnstBoxes}{157}
\newcommand{\EdgeUnstMinG}{7.1\cdot 10^{-5}}
\newcommand{\EdgeUnstMinNegP}{8.5\cdot 10^{-5}}
\newcommand{\EdgeWidthHighQ}{7.0\cdot 10^{-6}}
\newcommand{\EdgeWidthLowQ}{7.7\cdot 10^{-5}}

\newcommand{\GksCenterModBLo}{84.5}
\newcommand{\GksCenterModGRHi}{-7.38}
\newcommand{\GksCenterModHRLo}{1.34}
\newcommand{\GksCenterModRad}{1.1\cdot 10^{-16}}
\newcommand{\GksCenterModSpeed}{-0.3256}

\newcommand{\GksCenterModThetaPair}{0.35}
\newcommand{\GksCenterSupBLo}{81.1}
\newcommand{\GksCenterSupGRHi}{-11.8}
\newcommand{\GksCenterSupHRHi}{-0.257}
\newcommand{\GksCenterSupRad}{3.5\cdot 10^{-16}}
\newcommand{\GksCenterSupSpeed}{-0.4921}

\newcommand{\GksCenterSupThetaPair}{0.20}
\newcommand{\GksInvUnstBHi}{-74.1}
\newcommand{\GksInvUnstGRHi}{-17.1}
\newcommand{\GksInvUnstRad}{1.7\cdot 10^{-16}}
\newcommand{\GksInvUnstReLo}{7.23\cdot 10^{-3}}
\newcommand{\GksInvUnstSpeed}{-0.6612}
\newcommand{\GksReentUnstBHi}{-208}
\newcommand{\GksReentUnstGRHi}{-25.4}
\newcommand{\GksReentUnstRad}{1.5\cdot 10^{-15}}
\newcommand{\GksReentUnstReLo}{4.45\cdot 10^{-3}}
\newcommand{\GksReentUnstSpeed}{-0.8393}
\newcommand{\GksRescuedBLo}{138}
\newcommand{\GksRescuedGRHi}{-12.6}
\newcommand{\GksRescuedHRHi}{-0.544}
\newcommand{\GksRescuedRad}{1.3\cdot 10^{-15}}
\newcommand{\GksRescuedSpeed}{-0.1297}
\newcommand{\GksRescuedTheta}{1.2\cdot 10^{-3}}
\newcommand{\GksRescuedThetaPair}{0.15}
\newcommand{\GksWindowMidBLo}{59.1}
\newcommand{\GksWindowMidGRHi}{-4.66}
\newcommand{\GksWindowMidHRLo}{2.96}
\newcommand{\GksWindowMidRad}{5.0\cdot 10^{-16}}
\newcommand{\GksWindowMidSpeed}{-0.2594}

\newcommand{\GksWindowMidThetaPair}{0.20}
\newcommand{\GlueCount}{1227}
\newcommand{\GluePieces}{1230}
\newcommand{\NuMinusGZeroHi}{-8.1\cdot 10^{-6}}
\newcommand{\NuMinusGZeroLo}{1.0\cdot 10^{-5}}
\newcommand{\NuMinusStarHi}{0.5871983}
\newcommand{\NuMinusStarLo}{0.5871978}
\newcommand{\NuMinusStarWidth}{5.0\cdot 10^{-7}}
\newcommand{\NuPlusHZeroHi}{-1.0\cdot 10^{-5}}
\newcommand{\NuPlusHZeroLo}{1.3\cdot 10^{-5}}
\newcommand{\NuPlusStarHi}{0.7006567}
\newcommand{\NuPlusStarLo}{0.7006562}
\newcommand{\NuPlusStarWidth}{5.0\cdot 10^{-7}}

\newcommand{\PointTheta}{1.17}
\newcommand{\SubcellCount}{2295}
\newcommand{\UnstBoxes}{1103}
\newcommand{\UnstHiA}{0.70066}
\newcommand{\UnstHiB}{0.895}
\newcommand{\UnstLoA}{0.300}
\newcommand{\UnstLoB}{0.587185}
\newcommand{\UnstMinReHigh}{4.5\cdot 10^{-5}}
\newcommand{\UnstMinReLow}{1.6\cdot 10^{-8}}
\newcommand{\WinHiMaxGZero}{-8.45}
\newcommand{\WinLoMinHZero}{5.00}
\newcommand{\XiA}{0.0101}
\numberwithin{equation}{section}
\newtheorem{maintheorem}{Theorem}

\newtheorem{theorem}{Theorem}[section]
\newtheorem{proposition}[theorem]{Proposition}
\newtheorem{lemma}[theorem]{Lemma}
\newtheorem{corollary}[theorem]{Corollary}
\theoremstyle{definition}
\newtheorem{definition}[theorem]{Definition}
\newtheorem{remark}[theorem]{Remark}
\newcommand{\R}{\mathbb R}
\newcommand{\C}{\mathbb C}
\newcommand{\Z}{\mathbb Z}
\newcommand{\spec}{\operatorname{spec}}
\newcommand{\Rea}{\operatorname{Re}}
\newcommand{\Ima}{\operatorname{Im}}
\newcommand{\tr}{\operatorname{tr}}
\newcommand{\nrm}[1]{\lVert #1\rVert}

\newcommand{\per}{\mathrm{per}}
\newcommand{\Binv}{\widetilde{\mathcal B}}
\title{Diffusive stability and dispersive stability inversion of periodic waves in the generalized Kuramoto--Sivashinsky equation}
\author[1]{Nikita V. Konev\thanks{Corresponding author.}}
\author[2]{Fedor A. Vyazanitsyn}
\author[2]{Svetlana A. Fedorova}
\affil[1]{Faculty of Physics, ITMO~University, Saint Petersburg 197101, Russia}
\affil[2]{Computer Engineering Laboratory, Faculty of Software Engineering and Computer Systems,
ITMO~University, Saint Petersburg 197101, Russia}
\affil[ ]{\texttt{nvkonev@itmo.ru}, \texttt{faviazanitcyn@itmo.ru}}
\date{}
\begin{document}
\maketitle

\begin{abstract}
Barker, Johnson, Noble, Rodrigues and Zumbrun proved that diffusive spectral stability of a periodic
travelling wave of the generalized Kuramoto--Sivashinsky equation implies nonlinear modulational
stability, leaving concrete verification of diffusive stability open. We give computer-assisted proofs of
spectral stability and instability at finite parameters for odd stationary and non-symmetric dispersive
waves of $v_t+vv_y+v_{yy}+\delta v_{yyy}+\nu v_{yyyy}=0$. Without reflection symmetry, conservation-law
factorisation and the Galilean Jordan chain at $\xi=0$ force the critical two-mode determinant to vanish
to second order, reducing small-frequency diffusive decay uniformly down to $\xi=0$ to two
Bilharz--Hurwitz inequalities $G_R(\xi^2)<0$ and $\Binv(\xi^2)>0$. At $\delta=0$, interval enclosures
prove diffusive stability on $\nu\in[\BandLo,\BandHi]$ ($\theta_{\rm pair}\geq\BandMinThetaPair$),
$L^2(\R)$ instability on $[\UnstLoA,\UnstLoB]\cup[\UnstHiA,\UnstHiB]$, separation of diffusivity reversal
from Whitham hyperbolicity loss across the boundary windows with zeros in $(\NuMinusStarLo,\NuMinusStarHi)$
and $(\NuPlusStarLo,\NuPlusStarHi)$ of width $\NuMinusStarWidth$, and an interior overdamped real-axis
collision at $\nu=\CollNu$. For $\delta\ne0$, validated non-symmetric waves exhibit a complete
dispersive stability inversion between $\nu=9/20$ (unstable at $\delta=0$, stable at $\delta=1$) and
$\nu=16/25$ (stable at $\delta=0$, unstable at $\delta=1$ with $G_R<0$, $\Binv<0$), a re-entrant window in
$\delta$ at $\nu=29/50$, and diffusive stability in a transonic Whitham regime where $H_R(0)<0$ while
cubic coupling keeps $\Binv>0$. A monodromy rank lemma verifies the remaining hypotheses of Barker et al.,
yielding nonlinear modulational stability for every certified diffusively stable wave.
\end{abstract}

\section{Introduction and main results}\label{sec:intro}
The generalized Kuramoto--Sivashinsky (or Korteweg--de Vries--Kuramoto--Sivashinsky) equation
\begin{equation}\label{eq:gks-unscaled}
 u_t+uu_x+u_{xx}+\sigma u_{xxx}+u_{xxxx}=0,\qquad x\in\R,
\end{equation}
is a canonical long-wave evolution equation for hydrodynamically unstable interfaces, arising in surface
waves on inclined falling viscous liquid films, wrinkled reaction fronts and dispersive dissipative
continua~\cite{kawahara1972,fst1986,barnepomnyashchy1995,elginwu1996}. Its dynamics reflect the competition
among four physical mechanisms: quadratic advection $uu_x$ steepens wave fronts, second-order
anti-diffusion $u_{xx}$ injects energy at long wavelengths, fourth-order hyperviscosity $u_{xxxx}$
arrests short-wavelength growth, and third-order dispersion $\sigma u_{xxx}$ (originating in thin-film
hydrodynamics from surface-tension capillarity and hydrostatic pressure gradients) breaks spatial parity
and induces phase propagation, interpolating between the classical Kuramoto--Sivashinsky equation at
$\sigma=0$ and dispersive Kawahara-type wave regimes. On the whole real line, spatial translation
invariance and Galilean boost invariance force the linearised operator about any nonconstant periodic
travelling wave to possess a non-semisimple double eigenvalue at zero Bloch wavenumber. Consequently,
stability on $L^2(\R)$ cannot be decided by fixed-period periodic analysis or by sampling nonzero Bloch
frequencies alone: two coalescing spectral branches must be controlled uniformly on a punctured
neighbourhood of $\xi=0$, where the associated eigenvectors collapse into a Jordan block of length two.

In dissipative pattern-forming equations without a conservation law, such as the Swift--Hohenberg
equation, translation invariance generates a single isolated neutral mode at the origin and Eckhaus
diffusive stability can be proved analytically near onset by perturbation and renormalisation
arguments~\cite{schneider1996}. When a conservation law is present, local phase modulation couples at
leading order to mean-level transport through a two-by-two second-order Whitham modulation
system~\cite{johnsonzumbrun2010,jnrz2014}. For equation~\eqref{eq:gks-unscaled}, Barker, Johnson, Noble,
Rodrigues and Zumbrun~\cite{bjnrz} proved that diffusive spectral stability together with profile
nondegeneracy implies nonlinear modulational stability under small localised $L^1\cap H^K$ perturbations.
In that work, and again in the broader survey of conservation-law Turing patterns by Barker, Jung and
Zumbrun~\cite{barkerjungzumbrun2018}, the rigorous analytical or computer-assisted verification of
diffusive spectral stability in a concrete finite-parameter regime was singled out as the central
unresolved step. Analytical existence and stability results have since been obtained in small-amplitude
near-onset limits of related reaction--diffusion systems coupled to conservation
laws~\cite{sukhtayev2016,wheelerzumbrun2025}, while formal multi-scale asymptotics and numerical
continuation have predicted that third-order dispersion reshapes cellular stability domains in strongly
non-monotone ways~\cite{barnepomnyashchy1995,simbawa2010}.

Rigorous computer-assisted proofs for the classical Kuramoto--Sivashinsky equation ($\sigma=0$) have
previously established existence of steady states, global bifurcation branches, fixed-period
unstable-manifold dimensions and chaotic symbolic dynamics under periodic or odd-periodic boundary
conditions~\cite{zgliczynski2001,arioli2010,wilczak2020}; general functional-analytic validation methods
for nonlinear differential equations are surveyed in~\cite{vandenberglessard2015,gomezserrano2019}. Because
those investigations fix the spatial period, they restrict perturbations to $\xi=0$ and do not control the
continuous Bloch--Floquet spectrum on $L^2(\R)$ or its defective singularity at $\xi=0$. Closer to
full-line modulational stability, Barker~\cite{barker2014} gave an interval-arithmetic proof of spectral
stability for periodic roll waves of~\eqref{eq:gks-unscaled} in the singular small-amplitude KdV limit
$\sigma\to\infty$ by validating the limiting Bar--Nepomnyashchy stability index. Recent computer-assisted
spectral techniques have also enclosed full-line spectra of localised solitary waves via bounded-domain
periodisation~\cite{cadiot2024rigorous,cadiot2025stability} and classified small-Floquet Benjamin--Feir
thresholds for periodic water waves~\cite{chennguyen2026}. Yet for dissipative periodic waves of
conservation laws at fixed finite parameters, removing spatial parity has remained a structural bottleneck:
without odd reflection symmetry or a singular integrable limit, the reduced two-mode characteristic
polynomial acquires complex coefficients, an $O(\xi)$ transport drift that inflates naive Cauchy contour
estimates, and unequal damping rates along its two modulation branches. A full-Bloch stability and
instability proof for~\eqref{eq:gks-unscaled} at finite parameters, covering both $\sigma=0$ and
non-symmetric dispersive travelling waves at $\sigma\ne0$, has therefore remained open.

To fix the spatial period to $2\pi$, let $q>0$ denote the spatial wavenumber and introduce the rescaled
variables $y=qx$, $\widetilde t=q^2t$, $u(x,t)=qv(y,\widetilde t)$, $\nu=q^2$ and $\delta=\sigma q$.
Equation~\eqref{eq:gks-unscaled} becomes
\begin{equation}\label{eq:scaled}
 v_{\widetilde t}+vv_y+v_{yy}+\delta v_{yyy}+\nu v_{yyyy}=0.
\end{equation}
All spectral bounds below are stated in the scaled time $\widetilde t$; growth and decay rates for
\eqref{eq:gks-unscaled} differ only by the positive factor $q^2=\nu$. When $\delta=0$, equation~\eqref{eq:scaled}
admits odd stationary waves $v(-y)=-v(y)$ with phase speed $c=0$. Spatial reflection conjugates the Bloch
operator at wavenumber $\xi$ to the operator at $-\xi$, forcing the trace and determinant of the
two-dimensional critical subspace to be real and even in $\xi$. Any nonzero dispersion $\delta\ne0$
destroys this reflection symmetry: periodic waves travel with nonzero speed $c^*\ne0$, acquire nonzero
cosine harmonics, and exhibit complex Bloch characteristic coefficients with an $O(\xi)$ transport drift
and distinct damping rates along the two critical branches.

The central analytical step of this paper is a reflection-free regularisation of the two-dimensional
critical Riesz subspace. Rather than tracking individual eigenvalues near the defective origin, we work
with the trace $\tau(\xi)$ and determinant $\pi(\xi)$ of the finite-rank Riesz projection $\Pi_\xi$. In
Section~\ref{sec:pair} we prove that the conservation-law factorisation
$L_\xi=-(\partial_z+i\xi)\mathcal A_\xi$ combined with the Galilean chain $L_0V'=0$, $L_01=-V'$ forces not
only $\tau(0)=\pi(0)=0$, which holds for any rank-two zero cluster, but also $\pi'(0)=0$ without any
spatial symmetry assumption. Under reality symmetry alone, the invariants factor as
$\tau(\xi)=\xi^2G_R(\xi^2)+i\xi A(\xi^2)$ and $\pi(\xi)=\xi^2H_R(\xi^2)+i\xi^3H_I(\xi^2)$ with real
analytic coefficients of $w=\xi^2$. Applying the classical Bilharz criterion for complex
polynomials~\cite{bilharz1944} to the rescaled quadratic $\zeta^2-(\xi G_R+iA)\zeta+(H_R+i\xi H_I)=0$
reduces uniform quadratic decay $\Rea\lambda\leq-\theta_{\rm pair}\xi^2$ on $0<|\xi|\leq\xi_a$ to the two
scalar sign conditions $G_R(w)<0$ and $\Binv(w):=G_R^2H_R+G_RAH_I-H_I^2>0$, which reduce at $\delta=0$ to
$G<0$ and $H>0$. Pairing conjugate boundary sectors on $|\xi|=\rho'$ cancels the leading $O(\xi)$
imaginary drift before Cauchy derivative bounds are taken, permitting rigorous enclosure of both functions
down to $w=0$ in midpoint-radius interval arithmetic~\cite{arb}.

Our first main result resolves the full-line spectral stability problem for the classical odd stationary
branch at $\delta=0$.

\begin{maintheorem}[Classical KS stability band and exterior instability]\label{thm:main}
Set $\delta=0$ in~\eqref{eq:scaled}. There exists a continuous map $\nu\mapsto a^*(\nu)$ of real Fourier
sine coefficients on $[\UnstLoA,\UnstHiB]$, with $a^*_1(\nu)>0$, such that
\begin{equation}\label{eq:profile}
 v_\nu(y)=2\sum_{k\geq1}a^*_k(\nu)\sin(ky)
\end{equation}
is a real-analytic odd stationary solution of~\eqref{eq:scaled} of minimal spatial period $2\pi$. Along
this validated continuation branch:
\begin{enumerate}[label=(\roman*),leftmargin=*]
\item for every $\nu\in[\BandLo,\BandHi]$, the profile $v_\nu$ is diffusively spectrally stable in the
sense of Definition~\ref{def:diffusive}, and its critical eigenvalue pair obeys
$\Rea\lambda\leq-\theta_{\rm pair}\xi^2$ for all real $|\xi|\leq0.08$ with uniform constant
$\theta_{\rm pair}\geq\BandMinThetaPair$;
\item for every $\nu\in[\UnstLoA,\UnstLoB]\cup[\UnstHiA,\UnstHiB]$, at least one Bloch operator about
$v_\nu$ possesses an eigenvalue in $\{\Rea z>0\}$, and the linearised operator on $L^2(\R)$ is spectrally
unstable.
\end{enumerate}
\end{maintheorem}

\begin{figure}[t]
\centering\includegraphics[width=\linewidth]{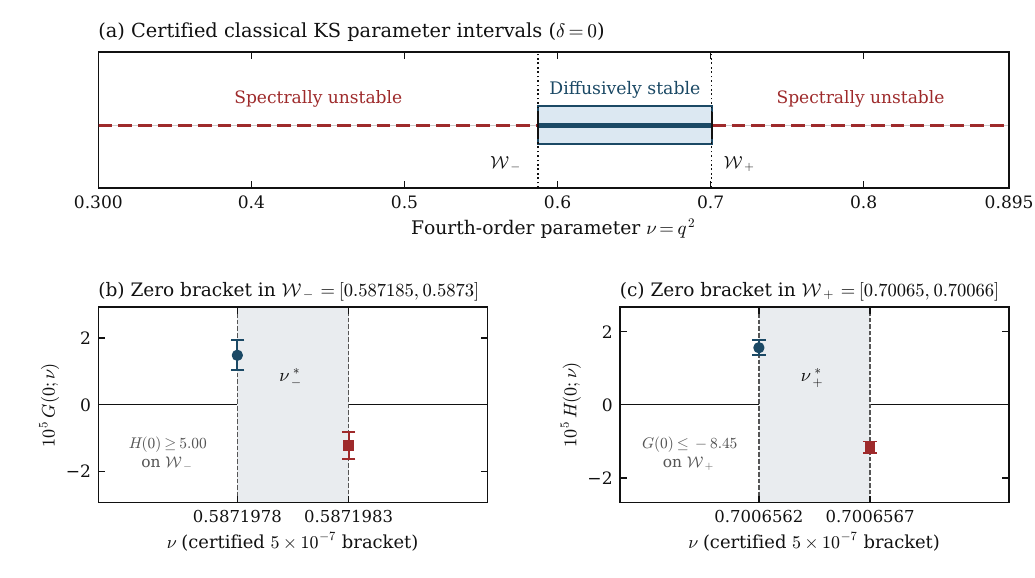}
\caption{Certified parameter intervals for the classical odd branch ($\delta=0$). Panel~(a) shows the
stable band $[\BandLo,\BandHi]$ and exterior unstable intervals on $[\UnstLoA,\UnstHiB]$. Panels~(b) and
(c) zoom onto the certified $\NuMinusStarWidth$-width zero brackets inside the transition windows
$\mathcal W_-$ and $\mathcal W_+$, plotting the opposite-sign interval enclosures of $G(0;\nu)$ and
$H(0;\nu)$ at the bracket endpoints alongside the uniform window bounds on $H(0)$ and $G(0)$
(Theorem~\ref{thm:whitham}).}
\label{fig:band}
\end{figure}

\begin{corollary}[Localization of the stability boundaries]\label{cor:windows}
Let $\mathcal S\subset[\UnstLoA,\UnstHiB]$ denote the set of parameters at which the branch of
Theorem~\ref{thm:main} is diffusively spectrally stable. Put $\mathcal W_-=[\UnstLoB,\BandLo]$ and
$\mathcal W_+=[\BandHi,\UnstHiA]$. Then
\begin{equation}\label{eq:stable-set}
 [\BandLo,\BandHi]\subset\mathcal S\subset(\UnstLoB,\UnstHiA),\qquad
 \partial\mathcal S\subset\mathcal W_-\cup\mathcal W_+.
\end{equation}
In terms of the wavenumber $q=\sqrt\nu$, the windows $\mathcal W_-$ and $\mathcal W_+$ are contained in
$\EdgeLowQ$ and $\EdgeHighQ$, of outward-rounded widths $\EdgeWidthLowQ$ and $\EdgeWidthHighQ$
(Table~\ref{tab:intervals} and Figure~\ref{fig:band}).
\end{corollary}
\begin{proof}
Every point of $(\BandLo,\BandHi)$ lies in the interior of $\mathcal S$ by Theorem~\ref{thm:main}(i),
whereas every point of $[\UnstLoA,\UnstLoB)\cup(\UnstHiA,\UnstHiB]$ has an open neighbourhood in
$[\UnstLoA,\UnstHiB]$ disjoint from $\mathcal S$ by Theorem~\ref{thm:main}(ii). Both inclusions in
\eqref{eq:stable-set} follow.
\end{proof}

Our second theorem looks inside the two narrow transition windows $\mathcal W_-$ and $\mathcal W_+$,
separates the two long-wave breakdown mechanisms predicted formally by Whitham theory, brackets the exact
zeros of the limiting invariants to width $\NuMinusStarWidth$, and establishes an interior spectral
collision on the negative real axis before the upper boundary is reached.

\begin{maintheorem}[Whitham transition mechanisms and interior spectral collision]\label{thm:whitham}
Along the classical branch of Theorem~\ref{thm:main} ($\delta=0$), every complementary (non-critical)
Bloch eigenvalue lies strictly in $\{\Rea z<0\}$ for all
$(\nu,\xi)\in(\mathcal W_-\cup\mathcal W_+)\times[-1/2,1/2]$, and the zero-frequency limits $G(0;\nu)$ and
$H(0;\nu)$ of Lemma~\ref{lem:invariants} depend continuously on $\nu$ across $\mathcal W_-$ and
$\mathcal W_+$. Furthermore:
\begin{enumerate}[label=(\roman*),leftmargin=*]
\item throughout the lower window $\mathcal W_-$, one has $H(0;\nu)\geq\WinLoMinHZero>0$, whereas
$G(0;\NuMinusStarLo)\geq\NuMinusGZeroLo>0$ and $G(0;\NuMinusStarHi)\leq\NuMinusGZeroHi<0$; consequently
there exists $\nu_-^*\in(\NuMinusStarLo,\NuMinusStarHi)$ of bracket width $\NuMinusStarWidth$ satisfying
$G(0;\nu_-^*)=0$ and $H(0;\nu_-^*)\geq\WinLoMinHZero>0$;
\item throughout the upper window $\mathcal W_+$, one has $G(0;\nu)\leq\WinHiMaxGZero<0$, whereas
$H(0;\NuPlusStarLo)\geq\NuPlusHZeroLo>0$ and $H(0;\NuPlusStarHi)\leq\NuPlusHZeroHi<0$; consequently
there exists $\nu_+^*\in(\NuPlusStarLo,\NuPlusStarHi)$ of bracket width $\NuPlusStarWidth$ satisfying
$H(0;\nu_+^*)=0$ and $G(0;\nu_+^*)\leq\WinHiMaxGZero<0$;
\item inside the stable band at $\nu=\CollNu\in[\BandLo,\BandHi]$, the rescaled critical discriminant
$D(w)=wG(w)^2-4H(w)$ satisfies $D(0)\leq\CollDZeroHi<0$ and $D(\CollXiSplit^2)\geq\CollDXiLo>0$, so the
complex-conjugate critical pair collides on the negative real axis at some Bloch frequency
$\xi_{\rm coll}\in(0,\CollXiSplit)$ and splits into two distinct negative real eigenvalues for larger
low frequencies.
\end{enumerate}
\end{maintheorem}

\begin{table}[t]
\centering\small
\begin{tabular}{>{\raggedright\arraybackslash}p{0.25\linewidth}l>{\raggedright\arraybackslash}p{0.46\linewidth}}
\toprule
Parameter region & Interval in $\nu$ & Certified spectral statement ($\delta=0$)\\
\midrule
Lower exterior & $[\UnstLoA,\UnstLoB]$ & spectrally unstable on $L^2(\R)$\\
Lower window $\mathcal W_-$ & $[\UnstLoB,\BandLo]$ & $H(0)\geq\WinLoMinHZero>0$; zero $\nu_-^*\in(\NuMinusStarLo,\NuMinusStarHi)$ of $G(0)$\\
Central stable band & $[\BandLo,\BandHi]$ & diffusively and nonlinearly stable ($\theta_{\rm pair}\geq\BandMinThetaPair$)\\
Upper window $\mathcal W_+$ & $[\BandHi,\UnstHiA]$ & $G(0)\leq\WinHiMaxGZero<0$; zero $\nu_+^*\in(\NuPlusStarLo,\NuPlusStarHi)$ of $H(0)$\\
Upper exterior & $[\UnstHiA,\UnstHiB]$ & spectrally unstable on $L^2(\R)$\\
\bottomrule
\end{tabular}
\caption{Certified decomposition of the parameter domain $[\UnstLoA,\UnstHiB]$ and Whitham transition
enclosures for the odd stationary KS branch ($\delta=0$). In terms of $q=\sqrt\nu$,
$\mathcal W_-\subset\EdgeLowQ$ and $\mathcal W_+\subset\EdgeHighQ$.}
\label{tab:intervals}
\end{table}

Our third main result applies the reflection-free Bilharz--Hurwitz framework to non-symmetric dispersive
travelling waves at $\delta>0$, revealing three phenomena absent from the dispersionless problem: a
complete reversal of stability between $\nu=9/20$ and $\nu=16/25$ when $\delta$ increases from $0$ to $1$,
diffusive stability past a transonic Whitham threshold where the real determinant limit $H_R(0)$ turns
negative, and a non-monotone stability window in $\delta$ at fixed wavenumber $\nu=29/50$.

\begin{figure}[t]
\centering\includegraphics[width=\linewidth]{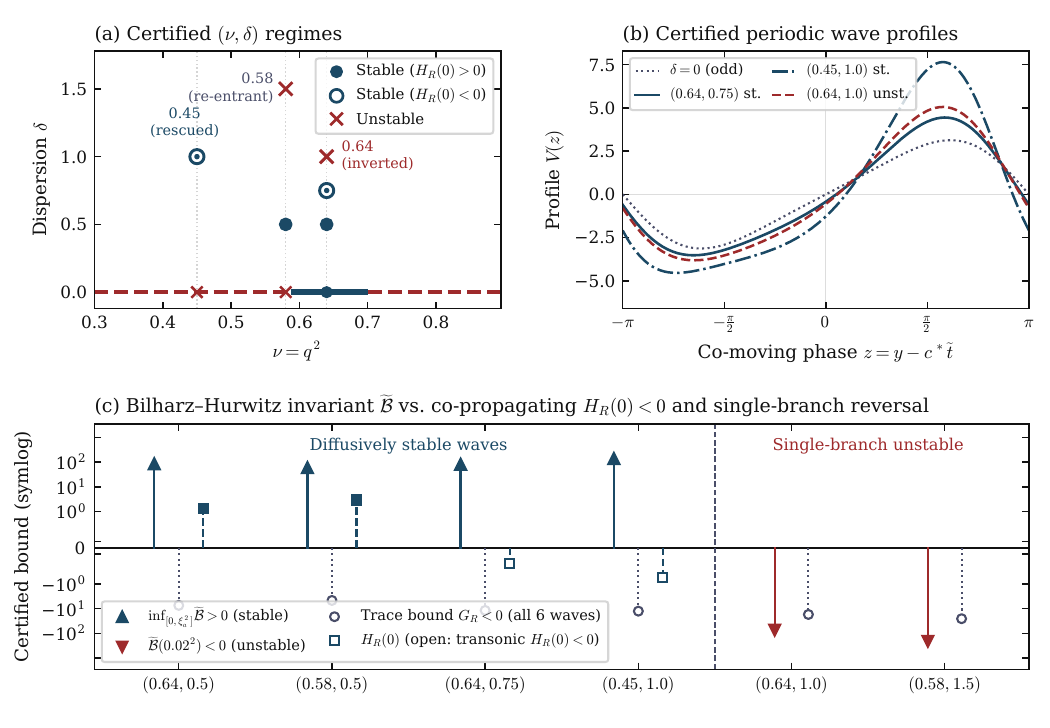}
\caption{Certified dispersive regimes and wave profiles from Theorem~\ref{thm:dispersive}. Panel~(a)
compares the $\delta=0$ parameter decomposition on the horizontal axis with the six validated
non-symmetric travelling waves at $\delta>0$. Panel~(b) plots the validated spatial profiles $V(z)$ on
$[-\pi,\pi]$ ($L^\infty$ validation error below $3\cdot 10^{-15}$), illustrating dispersive steepening and
loss of odd parity relative to $\delta=0$. Panel~(c) compares the certified bounds on $\Binv$, the trace
damping bound $G_R<0$ across all six waves, and $H_R(0)$ across the four stable waves (including the
transonic co-propagating cases $(0.64,0.75)$ and $(0.45,1.0)$ with $H_R(0)<0$).}
\label{fig:dispersive}
\end{figure}

\begin{maintheorem}[Dispersive stability inversion, transonic Whitham stability and re-entrant instability]\label{thm:dispersive}
For each of the six parameter pairs $(\nu,\delta)$ listed in Table~\ref{tab:dispersive},
equation~\eqref{eq:scaled} possesses a real-analytic $2\pi$-periodic mean-zero travelling wave
$v(y,\widetilde t)=V(y-c^*\widetilde t)$ without spatial reflection symmetry, satisfying $c^*<0$ and
$b_2^*\ne0$ within the validated $X_\omega^{\rm disp}$-ball of radius $r_0$ recorded in
Table~\ref{tab:dispersive}:
\begin{enumerate}[label=(\roman*),leftmargin=*]
\item at $(\nu,\delta)\in\{(9/20,1),\allowbreak\ (29/50,1/2),\allowbreak\ (16/25,1/2),\allowbreak\
(16/25,3/4)\}$, the travelling wave $V$ is diffusively spectrally stable (Definition~\ref{def:diffusive})
with explicit full-Bloch decay constant $\theta\geq\GksRescuedTheta$; in particular, at $(9/20,1)$ and
$(16/25,3/4)$ both Whitham characteristic velocities propagate leftward in the co-moving frame so that
$H_R(0)\leq\GksRescuedHRHi<0$ and $H_R(0)\leq\GksCenterSupHRHi<0$, while cubic dispersive coupling keeps
$\Binv(w)\geq\GksRescuedBLo>0$ and $\Binv(w)\geq\GksCenterSupBLo>0$ throughout the low-frequency interval;
\item at $(\nu,\delta)\in\{(16/25,1),(29/50,3/2)\}$, the travelling wave $V$ is spectrally unstable on
$L^2(\R)$: at $\xi=0.079$ an isolated Bloch eigenvalue satisfies $\Rea\lambda\geq\GksInvUnstReLo>0$ and
$\Rea\lambda\geq\GksReentUnstReLo>0$, respectively, while at $\xi=0.02$ the critical trace remains
negative ($G_R\leq\GksInvUnstGRHi<0$ and $G_R\leq\GksReentUnstGRHi<0$) whereas
$\Binv\leq\GksInvUnstBHi<0$ and $\Binv\leq\GksReentUnstBHi<0$ force one critical branch into
$\{\Rea z>0\}$.
\end{enumerate}
In particular, comparing $\delta=0$ (Theorem~\ref{thm:main}) with $\delta=1$ reverses the stability of
the periodic waves at $\nu=9/20$ and $\nu=16/25$, while the slice $\delta\in\{0,1/2,3/2\}$ at $\nu=29/50$
passes from instability to diffusive stability and back to instability (Figure~\ref{fig:dispersive}).
\end{maintheorem}

\begin{table}[t]
\centering\footnotesize\setlength{\tabcolsep}{3.6pt}
\begin{tabular}{lll>{\raggedright\arraybackslash}p{0.29\linewidth}l>{\raggedright\arraybackslash}p{0.20\linewidth}}
\toprule
$(\nu,\delta)$ & Speed $c^*$ & Radius $r_0$ & Certified low-frequency bounds & Spectral rate & Change from $\delta=0$\\
\midrule
$(0.45,1.0)$ & $\GksRescuedSpeed$ & $\GksRescuedRad$ & $G_R\leq\GksRescuedGRHi$, $\Binv\geq\GksRescuedBLo$, $H_R(0)\leq\GksRescuedHRHi$ & $\theta_{\rm pair}\geq\GksRescuedThetaPair$ & unstable $\to$ stable ($H_R(0)<0$)\\
$(0.58,0.5)$ & $\GksWindowMidSpeed$ & $\GksWindowMidRad$ & $G_R\leq\GksWindowMidGRHi$, $\Binv\geq\GksWindowMidBLo$, $H_R(0)\geq\GksWindowMidHRLo$ & $\theta_{\rm pair}\geq\GksWindowMidThetaPair$ & unstable $\to$ stable\\
$(0.64,0.5)$ & $\GksCenterModSpeed$ & $\GksCenterModRad$ & $G_R\leq\GksCenterModGRHi$, $\Binv\geq\GksCenterModBLo$, $H_R(0)\geq\GksCenterModHRLo$ & $\theta_{\rm pair}\geq\GksCenterModThetaPair$ & stable $\to$ stable\\
$(0.64,0.75)$ & $\GksCenterSupSpeed$ & $\GksCenterSupRad$ & $G_R\leq\GksCenterSupGRHi$, $\Binv\geq\GksCenterSupBLo$, $H_R(0)\leq\GksCenterSupHRHi$ & $\theta_{\rm pair}\geq\GksCenterSupThetaPair$ & stable $\to$ stable ($H_R(0)<0$)\\
$(0.64,1.0)$ & $\GksInvUnstSpeed$ & $\GksInvUnstRad$ & $G_R(0.02^2)\leq\GksInvUnstGRHi$, $\Binv(0.02^2)\leq\GksInvUnstBHi$ & $\Rea\lambda\geq\GksInvUnstReLo$ & stable $\to$ unstable\\
$(0.58,1.5)$ & $\GksReentUnstSpeed$ & $\GksReentUnstRad$ & $G_R(0.02^2)\leq\GksReentUnstGRHi$, $\Binv(0.02^2)\leq\GksReentUnstBHi$ & $\Rea\lambda\geq\GksReentUnstReLo$ & re-entrant unstable\\
\bottomrule
\end{tabular}
\caption{Validated non-symmetric dispersive travelling waves of~\eqref{eq:scaled}
(Theorem~\ref{thm:dispersive}). For the four diffusively stable waves, the full-Bloch decay bound
$\Rea\lambda\leq-\theta\xi^2$ holds with $\theta\geq\GksRescuedTheta$; for the two unstable waves, the
lower bound on $\Rea\lambda$ is certified at $\xi=0.079$.}
\label{tab:dispersive}
\end{table}

\paragraph{Organization of the paper.}
Section~\ref{sec:setting} formulates the steady and travelling-wave Fourier systems in exponentially
weighted sequence spaces and summarizes the holomorphic and symmetry properties of the Bloch operators.
Section~\ref{sec:pair} proves the conservation-law vanishing lemma $\pi'(0)=0$, derives the unified
Bilharz--Hurwitz Riesz-cluster criterion together with its Doppler-invariance interpretation, and
completes the uniform diffusive decay estimate. Section~\ref{sec:bounds} establishes the explicit
Fourier-tail, Gershgorin-row, Schur-complement moment, and drift-cancelled Cauchy sign-chain inequalities
evaluated by the computer. Section~\ref{sec:profiles} gives the radii-polynomial validation of symmetric
parameter boxes and non-symmetric dispersive profiles and links all classical pieces to a single
continuation branch. Section~\ref{sec:application} combines the interval certificates to prove
Theorems~\ref{thm:main}, \ref{thm:whitham} and~\ref{thm:dispersive} and illustrates the certified critical
spectral trajectories. Section~\ref{sec:nonlinear} proves the monodromy rank lemma for arbitrary
$\delta\in\R$ and deduces nonlinear modulational stability (Corollary~\ref{cor:nonlinear})
from~\cite[Theorem~1.1]{bjnrz}. Section~\ref{sec:discussion} synthesizes the methodological conclusions,
physical mechanisms and open problems, Section~\ref{sec:verification} describes the independent
verification program and partial Lean~4 formalisation, and Appendix~\ref{app:release} indexes the
certificate runs.

\section{Periodic profiles and the Bloch spectral problem}\label{sec:setting}
Passing to the co-moving coordinate $z=y-c\widetilde t$, we seek $2\pi$-periodic mean-zero travelling
profiles $V(z)$ of~\eqref{eq:scaled} in the real and complex Fourier representations
\begin{equation}\label{eq:fourier-profile}
 V(z)=\sum_{k\geq1}\bigl(2a_k\sin(kz)+2b_k\cos(kz)\bigr)
     =\sum_{j\in\Z\setminus\{0\}}\widehat V_j e^{ijz},\qquad
 \widehat V_k=b_k-ia_k,\quad \widehat V_{-k}=\overline{\widehat V_k}\quad(k\geq1).
\end{equation}
Spatial translation $z\mapsto z+z_0$ rotates the first complex harmonic $\widehat V_1$ in $\C$; imposing
the phase condition $b_1=0$ together with $a_1>0$ selects a unique translate whenever the fundamental
harmonic is nonzero. Integrating the steady equation once on $(0,2\pi)$ with mean-zero integration
constant $Q=\frac{1}{4\pi}\int_0^{2\pi}V(z)^2\,dz$ gives the third-order profile ODE
\begin{equation}\label{eq:integrated-ode}
 \nu V'''+\delta V''+V'-cV+\tfrac12V^2=Q.
\end{equation}
Projecting onto $\sin(kz)$ and $\cos(kz)$ for $k\geq1$, and setting $\alpha_k=\nu k^4-k^2$ and
$\beta_k=ck+\delta k^3$, we obtain the algebraic Fourier system
\begin{equation}\label{eq:gks-profile-map}
 F_k^{\sin}(a,b,c)=\alpha_k a_k+\beta_k b_k-\tfrac{k}{2}\Rea(\widehat V*\widehat V)_k=0,\qquad
 F_k^{\cos}(a,b,c)=\alpha_k b_k-\beta_k a_k-\tfrac{k}{2}\Ima(\widehat V*\widehat V)_k=0.
\end{equation}
When $\delta=0$, choosing $c=0$ and $b_k=0$ for all $k\geq1$ satisfies $F_k^{\cos}=0$ identically and
reduces $F_k^{\sin}=0$ to the odd stationary profile map
\begin{equation}\label{eq:profile-map}
 F_k(a;\nu)=(\nu k^4-k^2)a_k+\frac{k}{2}(s*s)_k=0\qquad(k\geq1),
\end{equation}
where $s$ denotes the odd extension $s_k=a_k$, $s_{-k}=-a_k$, $s_0=0$, so that $\widehat V_j=-is_j$. We
validate odd stationary profiles in the weighted $\ell^1$ Banach space
\begin{equation}\label{eq:sequence-space}
 X_\omega=\left\{a=(a_k)_{k\geq1}:\nrm a_\omega=\sum_{k\geq1}|a_k|\omega^k<\infty\right\},
 \qquad\omega=1.05,
\end{equation}
and non-symmetric dispersive triples $(c,a,b)$ with $b_1=0$ in the product space
$X_\omega^{\rm disp}=\R\times\{(a,b):b_1=0,\ \sum_{k\geq1}(|a_k|+|b_k|)\omega^k<\infty\}$ endowed with
the norm $\nrm{(c,a,b)}_\omega=|c|+\sum_{k\geq1}(|a_k|+|b_k|)\omega^k$. Any element of $X_\omega$ or
$X_\omega^{\rm disp}$ defines a real-analytic $2\pi$-periodic function on the complex strip
$|\Ima z|<\log\omega$.

Linearising~\eqref{eq:scaled} in the co-moving frame $z=y-c\widetilde t$ about a smooth profile $V$ and
applying the Bloch--Floquet decomposition $w(z)e^{i\xi z}$ for $\xi\in[-1/2,1/2]$ leads to the family of
closed linear operators on complex $L^2_\per(0,2\pi)$ with common $\xi$-independent domain
$D(L_\xi)=H^4_\per(0,2\pi)$,
\begin{equation}\label{eq:bloch-operator}
 L_\xi=-D_\xi\mathcal A_\xi,\qquad D_\xi=\partial_z+i\xi,\qquad
 \mathcal A_\xi=\nu D_\xi^3+\delta D_\xi^2+D_\xi-c+V.
\end{equation}
We write $L_{\nu,\xi}$ when emphasizing parameter dependence along the $\delta=0$ family. Because the
fourth-order term $-\nu D_\xi^4$ is elliptic with $\nu>0$ and all lower-order terms have relative bound
zero with respect to $\partial_z^4$, each $L_\xi$ has compact resolvent, and $\xi\mapsto L_\xi$ extends to
an entire holomorphic family in $\mathcal B(H^4_\per,L^2_\per)$ depending continuously in operator norm on
$(c,V)\in\R\times W^{1,\infty}_\per$. In the exponential Fourier basis $\{e^{ijz}\}_{j\in\Z}$, setting
$\mu_j=j+\xi$ and $s_k:=i\widehat V_k=a_k+ib_k$ for $k\geq1$, $s_{-k}=-a_k+ib_k$, $s_0=0$, the operator
takes the sequence form
\begin{equation}\label{eq:bloch-matrix}
 (L_\xi w)_j=d_jw_j-\mu_j\sum_{m\in\Z}s_{j-m}w_m,\qquad
 d_j=-\nu\mu_j^4+i\delta\mu_j^3+\mu_j^2+ic\mu_j.
\end{equation}

Since $V$, $c$, $\nu$ and $\delta$ are real, complex conjugation in physical space obeys
$\overline{L_\xi w}=L_{-\bar\xi}\bar w$, which implies the universal reality symmetry
\begin{equation}\label{eq:reality-symmetry}
 \spec L_{-\bar\xi}=\overline{\spec L_\xi}.
\end{equation}
For real $\xi$, equation~\eqref{eq:reality-symmetry} gives $\spec L_{-\xi}=\overline{\spec L_\xi}$, so
spectral half-plane bounds verified on $[0,1/2]$ extend automatically to $[-1/2,1/2]$. For complex $\xi$,
equation~\eqref{eq:reality-symmetry} maps the closed right half-disc $\{|\xi|\leq\rho,\ \Rea\xi\geq0\}$
onto the closed left half-disc $\{|\xi|\leq\rho,\ \Rea\xi\leq0\}$, halving the complex domain required for
Riesz cluster counting. When $\delta=0$, $c=0$ and $V$ is odd, spatial reflection $(\mathcal Rf)(z)=f(-z)$
satisfies $\mathcal RD_\xi\mathcal R=-D_{-\xi}$ and $\mathcal R(V\,\cdot)\mathcal R=-V\,\cdot$, so the two
minus signs in $-D_\xi(V\,\cdot)$ cancel and $\mathcal RL_{\nu,\xi}\mathcal R=L_{\nu,-\xi}$. Together with
\eqref{eq:reality-symmetry} this yields the enhanced symmetries
\begin{equation}\label{eq:symmetries}
 \spec L_{\nu,-\xi}=\spec L_{\nu,\xi},\qquad
 \spec L_{\nu,\bar\xi}=\overline{\spec L_{\nu,\xi}},
\end{equation}
which reduce complex-disc checks at $\delta=0$ to the first quadrant. Finally, for every $\delta,c\in\R$,
differentiating~\eqref{eq:integrated-ode} gives $\mathcal A_0V'=0$, while $\mathcal A_01=-c+V$ differentiates
to $V'$. Spatial translation and the Galilean symmetry
$V(z)\mapsto V(z-\varepsilon\widetilde t)+\varepsilon$ of~\eqref{eq:scaled} thus generate the exact neutral
chain at $\xi=0$:
\begin{equation}\label{eq:jordan}
 L_0V'=0,\qquad L_01=-V'.
\end{equation}
For any nonconstant periodic profile $V$, the functions $V'$ and $1$ are orthogonal in $L^2_\per(0,2\pi)$
and therefore linearly independent.

\begin{definition}\label{def:diffusive}
A periodic travelling profile $V$ of~\eqref{eq:scaled} is \emph{diffusively spectrally stable} if, for all
real $\xi\in[-1/2,1/2]$,
\begin{enumerate}[label=(D\arabic*),leftmargin=*]
\item $\spec L_\xi\subset\{\Rea z<0\}$ whenever $\xi\neq0$, and
$\spec L_0\subset\{\Rea z<0\}\cup\{0\}$;
\item there exists $\theta>0$ such that $\Rea\lambda\leq-\theta\xi^2$ for every
$\lambda\in\spec L_\xi$;
\item the eigenvalue $z=0$ of $L_0$ has algebraic multiplicity two.
\end{enumerate}
\end{definition}

\section{A reflection-free Bilharz--Hurwitz criterion for the critical pair}\label{sec:pair}
\begin{figure}[t]
\centering\includegraphics[width=0.96\linewidth]{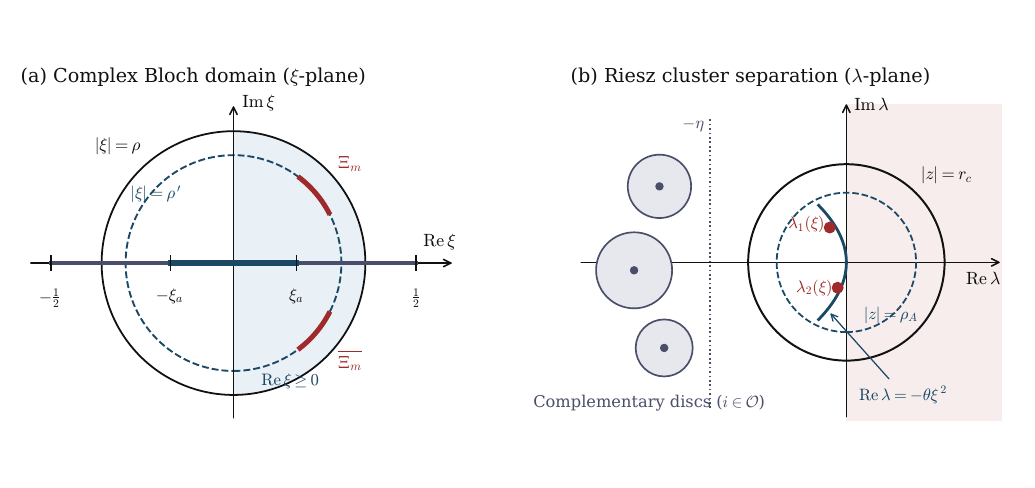}
\caption{Complex-plane geometry of the low-frequency proof (schematic). Panel~(a) shows the Brillouin
zone $[-1/2,1/2]$, the low-frequency interval $[-\xi_a,\xi_a]$, the Riesz-separation disc $|\xi|\leq\rho$
(reduced to the shaded half-disc $\Rea\xi\geq0$ by~\eqref{eq:reality-symmetry}), and conjugate boundary
sectors $\Xi_m,\overline{\Xi_m}$ on the Cauchy circle $|\xi|=\rho'$. Panel~(b) shows the Riesz circle
$|z|=r_c$ and Schur contour $|z|=\rho_A$ in the $\lambda$-plane separating the critical pair
$\lambda_{1,2}(\xi)$ from the complementary Gershgorin discs in $\Rea\lambda\leq-\eta<0$.}
\label{fig:proof-structure}
\end{figure}

Fix $(\nu,\delta)$ and suppose that a fixed circle $\Gamma_c=\{|z|=r_c\}$ separates two eigenvalues of
$L_\xi$ (counted with algebraic multiplicity) from the remainder of $\spec L_\xi$ for all complex $\xi$ in
the closed disc $|\xi|\leq\rho$; see Figure~\ref{fig:proof-structure}. The Riesz spectral projection
\[
 \Pi_\xi=\frac{1}{2\pi i}\int_{|z|=r_c}(z-L_\xi)^{-1}\,dz
\]
then has constant rank two and depends holomorphically on $|\xi|\leq\rho$.

In a general rank-two analytic perturbation of a zero Jordan block $\bigl(\begin{smallmatrix}0&-1\\
0&0\end{smallmatrix}\bigr)$, a linear perturbation of the lower-left entry produces a determinant of order
$O(\xi)$ and Puiseux eigenvalues of order $O(\sqrt{|\xi|})$. Our first lemma shows that the
conservation-law divergence form $L_\xi=-D_\xi\mathcal A_\xi$ combined with $\mathcal A_0V'=0$ eliminates
this $O(\xi)$ determinant term identically, even without spatial reflection symmetry.

\Needspace{15\baselineskip}
\begin{lemma}[Second-order vanishing of the determinant and regularised invariants]\label{lem:invariants}
Suppose $|z|=r_c$ separates a rank-two Riesz subspace $\operatorname{ran}\Pi_\xi$ of $L_\xi$ for all
$|\xi|\leq\rho$, where $L_\xi=-D_\xi\mathcal A_\xi$ is the Bloch operator~\eqref{eq:bloch-operator} about a
nonconstant profile $V$ solving~\eqref{eq:integrated-ode}, so that both eigenvalues inside $|z|<r_c$ vanish
at $\xi=0$. Define the finite-rank trace and determinant
\begin{equation}\label{eq:invariants}
 \tau(\xi)=\tr(L_\xi\Pi_\xi),\qquad
 \pi(\xi)=\tfrac12\left\{\tau(\xi)^2-\tr(L_\xi^2\Pi_\xi)\right\}.
\end{equation}
Then $\tau$ and $\pi$ are holomorphic on $|\xi|\leq\rho$, satisfy $\tau(0)=\pi(0)=\pi'(0)=0$, and obey the
reality identities $\tau(-\bar\xi)=\overline{\tau(\xi)}$ and $\pi(-\bar\xi)=\overline{\pi(\xi)}$.
Consequently, there exist holomorphic functions $G_R,A,H_R,H_I$ on $|w|<\rho^2$, all real-valued for real
$w\in[0,\rho^2)$, such that
\begin{equation}\label{eq:regularisation-general}
 \tau(\xi)=\xi^2G_R(\xi^2)+i\xi A(\xi^2),\qquad
 \pi(\xi)=\xi^2H_R(\xi^2)+i\xi^3H_I(\xi^2),
\end{equation}
and the two critical eigenvalues are the roots of $\lambda^2-\tau(\xi)\lambda+\pi(\xi)=0$. When
$\delta=0$, $c=0$ and $V$ is odd, reflection symmetry~\eqref{eq:symmetries} implies $A\equiv H_I\equiv0$,
reducing~\eqref{eq:regularisation-general} to
\begin{equation}\label{eq:regularisation}
 \tau(\xi)=\xi^2G(\xi^2),\qquad\pi(\xi)=\xi^2H(\xi^2),
\end{equation}
with $G:=G_R$ and $H:=H_R$.
\end{lemma}
\begin{proof}
Holomorphicity of $\tau$ and $\pi$ follows from the contour integral defining $\Pi_\xi$, and the Cayley--Hamilton
identity on the two-dimensional space $\operatorname{ran}\Pi_\xi$ identifies $\pi(\xi)$ with
$\det(L_\xi|_{\operatorname{ran}\Pi_\xi})$. Physical-space conjugation $Cw=\bar w$ satisfies
$C\Pi_\xi C=\Pi_{-\bar\xi}$, which yields $\tau(-\bar\xi)=\overline{\tau(\xi)}$ and
$\pi(-\bar\xi)=\overline{\pi(\xi)}$. In the power series $\tau(\xi)=\sum_{m\geq0}\tau_m\xi^m$ and
$\pi(\xi)=\sum_{m\geq0}\pi_m\xi^m$, every even-index coefficient is therefore real and every odd-index
coefficient is purely imaginary. Since both critical eigenvalues vanish at $\xi=0$, one has
$\tau_0=\pi_0=0$.

To verify that $\pi_1=\pi'(0)=0$, note from~\eqref{eq:jordan} and $\operatorname{rank}\Pi_0=2$ that
$\operatorname{ran}\Pi_0=\operatorname{span}\{V',1\}$. For $|\xi|$ small, the vectors $e_1(\xi)=\Pi_\xi V'$
and $e_2(\xi)=\Pi_\xi 1$ form a holomorphic basis of $\operatorname{ran}\Pi_\xi$. Because
$L_0=-\partial_z\mathcal A_0$ maps $H^4_\per(0,2\pi)$ into mean-zero functions, the normalized constant
$f_0=(2\pi)^{-1}1$ belongs to $\ker L_0^*$ and satisfies $\langle f_0,V'\rangle=0$ and
$\langle f_0,1\rangle=1$. Set $f_2(\xi)=\Pi_\xi^*f_0$ and choose a holomorphic dual vector
$f_1(\xi)\in\operatorname{ran}\Pi_\xi^*$ completing a biorthogonal pair $\langle f_j(\xi),e_k(\xi)\rangle=\delta_{jk}$.
The matrix $M_{jk}(\xi)=\langle f_j(\xi),L_\xi e_k(\xi)\rangle$ representing $L_\xi|_{\operatorname{ran}\Pi_\xi}$
satisfies $M_{11}(0)=0$, $M_{12}(0)=-1$, $M_{21}(0)=0$ and $M_{22}(0)=0$ by~\eqref{eq:jordan}.
Differentiating $\pi(\xi)=M_{11}(\xi)M_{22}(\xi)-M_{12}(\xi)M_{21}(\xi)$ at $\xi=0$ gives
$\pi'(0)=M_{21}'(0)$.

Write $f_2(\xi)=f_0+\xi\widetilde f(\xi)$ with $\widetilde f$ smooth in real $\xi$ near zero. Using
$L_\xi=-D_\xi\mathcal A_\xi$ and $D_\xi^*f_0=(-\partial_z+i\xi)f_0=i\xi f_0$ for real $\xi$, we obtain
\[
 M_{21}(\xi)=\langle f_0,-D_\xi\mathcal A_\xi e_1(\xi)\rangle
             +\xi\langle\widetilde f(\xi),L_\xi e_1(\xi)\rangle
            =-i\xi\langle f_0,\mathcal A_\xi e_1(\xi)\rangle
             +\xi\langle\widetilde f(\xi),L_\xi e_1(\xi)\rangle.
\]
At $\xi=0$, both $\mathcal A_0e_1(0)=\mathcal A_0V'=0$ and $L_0e_1(0)=L_0V'=0$ are zero, so both inner
products on the right-hand side vanish at $\xi=0$ and are $O(\xi)$ as $\xi\to0$. Thus $M_{21}(\xi)=O(\xi^2)$,
which proves $\pi'(0)=0$. Separating even and odd powers in $\tau$ and $\pi$ gives~\eqref{eq:regularisation-general};
under the additional reflection symmetry~\eqref{eq:symmetries}, $\tau$ and $\pi$ are even functions of
$\xi$, so $A$ and $H_I$ vanish identically.
\end{proof}

\begin{remark}\label{rem:conservation-necessary}
The divergence factorisation $L_\xi=-D_\xi\mathcal A_\xi$ cannot be omitted from Lemma~\ref{lem:invariants}.
The $2\times2$ family $M_{\rm nc}(\xi)=\bigl(\begin{smallmatrix}0&-1\\ -i\xi&0\end{smallmatrix}\bigr)$
satisfies $M_{\rm nc}(-\bar\xi)=\overline{M_{\rm nc}(\xi)}$ and possesses the same Jordan block at $\xi=0$,
yet has $\pi(\xi)=-i\xi$ with $\pi'(0)=-i\ne0$; its eigenvalues $\pm e^{-i\pi/4}\sqrt\xi$ have real part
$+\sqrt{\xi/2}>0$ for all $\xi>0$.
\end{remark}

To formulate the stability condition for the complex quadratic $\lambda^2-\tau(\xi)\lambda+\pi(\xi)=0$, we
introduce the analytic scalar function
\begin{equation}\label{eq:bilharz-def}
 \Binv(w):=G_R(w)^2H_R(w)+G_R(w)A(w)H_I(w)-H_I(w)^2,\qquad |w|<\rho^2.
\end{equation}
Before stating the uniform finite-frequency estimate, it is instructive to interpret~\eqref{eq:bilharz-def}
at $w=0$ in terms of Whitham modulation expansions. Whenever the two critical branches expand smoothly for
small real $\xi$ as $\lambda_j(\xi)=-ia_j\xi-b_j\xi^2+O(\xi^3)$ ($j=1,2$), matching powers of $\xi$ in
$\lambda_1+\lambda_2$ and $\lambda_1\lambda_2$ yields
\begin{equation}\label{eq:whitham-identification}
 A(0)=-(a_1+a_2),\quad G_R(0)=-(b_1+b_2),\quad H_R(0)=-a_1a_2,\quad H_I(0)=a_1b_2+a_2b_1,
\end{equation}
where $a_1,a_2$ are the Whitham characteristic velocities measured in the co-moving frame of the wave and
$b_1,b_2$ are the directional diffusivities of the two modulation modes. Substituting~\eqref{eq:whitham-identification}
into~\eqref{eq:bilharz-def} produces the exact identity
\begin{equation}\label{eq:bilharz-zero}
 \Binv(0)=(a_1-a_2)^2b_1b_2.
\end{equation}
Identity~\eqref{eq:bilharz-zero} reveals why $\Binv$ is the natural stability invariant for travelling
waves: shifting the reference frame velocity by $u_0\in\R$ shifts both characteristic speeds by
$a_j\mapsto a_j+u_0$ while leaving $(a_1-a_2)^2b_1b_2$ invariant. By contrast, $H_R(0)=-a_1a_2$ is not
Doppler-invariant: when dispersion accelerates the carrier wave across a sonic point ($a_j=0$) so that
both Whitham characteristics propagate in the same direction relative to the wave ($a_1,a_2<0$), $H_R(0)$
becomes strictly negative even though both branches remain strictly hyperbolic ($a_1\ne a_2$) and
strictly dissipative ($b_1,b_2>0$).

\Needspace{14\baselineskip}
\begin{theorem}[Unified Bilharz--Hurwitz criterion]\label{thm:pair}
Assume the hypotheses of Lemma~\ref{lem:invariants}, let $0<\xi_a<\rho$, and define $\Binv(w)$
by~\eqref{eq:bilharz-def}.
\begin{enumerate}[label=(\roman*),leftmargin=*]
\item For every real $\xi>0$ ($w=\xi^2$), write the two roots of $\lambda^2-\tau(\xi)\lambda+\pi(\xi)=0$
as $\lambda_j(\xi)=\xi(-x_j+iy_j)$ with $x_j,y_j\in\R$. Then
\begin{equation}\label{eq:bilharz-identity}
\begin{aligned}
 w\Binv(w)&=x_1x_2\bigl[wG_R(w)^2+(y_1-y_2)^2\bigr],\\
 wG_R(w)^2+(y_1-y_2)^2&=wG_R(w)^2+A(w)^2+4H_R(w)-4x_1x_2.
\end{aligned}
\end{equation}
\item Suppose that for all $w\in[0,\xi_a^2]$ one has
\begin{equation}\label{eq:bilharz-bounds}
 G_R(w)\leq-g_0<0,\quad \Binv(w)\geq\beta_0>0,\quad
 |G_R(w)|\leq B_G,\quad |A(w)|\leq B_A,\quad |H_R(w)|\leq B_H.
\end{equation}
Then for every real $\xi$ with $0<|\xi|\leq\xi_a$, both critical eigenvalues satisfy
\begin{equation}\label{eq:pair-theta-general}
 \Rea\lambda\leq-\theta_{\rm pair}\xi^2,\qquad
 \theta_{\rm pair}=\frac{\beta_0}{B_G(\xi_a^2B_G^2+B_A^2+4B_H)}>0,
\end{equation}
and at $w=0$ the Whitham speeds are real and distinct, $A(0)^2+4H_R(0)>0$. In the reflection-symmetric
case $A\equiv H_I\equiv0$ (where $\Binv=G^2H$), assuming $G(w)\leq-g_0<0$, $H(w)\geq h_0>0$ and
$|G(w)|\leq B_G$ on $[0,\xi_a^2]$ yields the sharper decay constant
\begin{equation}\label{eq:pair-theta}
 \Rea\lambda\leq-\theta_{\rm pair}\xi^2,\qquad
 \theta_{\rm pair}=\min\left\{g_0/2,\ h_0/(B_G\xi_a^2)\right\}>0.
\end{equation}
\item Conversely, if at a single nonzero real wavenumber $\xi$ either $G_R(\xi^2)>0$ or $\Binv(\xi^2)<0$
(the latter reducing to $\pi(\xi)<0$ when $A\equiv H_I\equiv0$), then at least one critical eigenvalue has
strictly positive real part.
\end{enumerate}
\end{theorem}
\begin{proof}
Setting $\lambda=\xi\zeta$ for $\xi>0$ transforms the critical quadratic into
$\zeta^2-(\xi G_R+iA)\zeta+(H_R+i\xi H_I)=0$, whose roots are $\zeta_j=-x_j+iy_j$. Equating real and
imaginary parts in Vieta's formulas gives $-(x_1+x_2)=\xi G_R$, $y_1+y_2=A$, $x_1x_2-y_1y_2=H_R$, and
$-(x_1y_2+x_2y_1)=\xi H_I$. Direct polynomial expansion of
$(\xi G_R)^2H_R+(\xi G_R)A(\xi H_I)-(\xi H_I)^2$ in terms of $x_1,x_2,y_1,y_2$ produces
$x_1x_2[(x_1+x_2)^2+(y_1-y_2)^2]$, which coincides with the first line of~\eqref{eq:bilharz-identity};
the identity $(y_1+y_2)^2+4(x_1x_2-y_1y_2)=(y_1-y_2)^2+4x_1x_2$ gives the second line.

Assume~\eqref{eq:bilharz-bounds} holds on $[0,\xi_a^2]$. For every $\xi\in(0,\xi_a]$ we have $w\Binv(w)>0$,
so the first line of~\eqref{eq:bilharz-identity} forces $x_1x_2>0$ and $wG_R(w)^2+(y_1-y_2)^2>0$. Since
$x_1+x_2=-\xi G_R(w)\geq g_0\xi>0$, both $x_1$ and $x_2$ are strictly positive. By the second line
of~\eqref{eq:bilharz-identity},
\[
 0<wG_R(w)^2+(y_1-y_2)^2<wG_R(w)^2+A(w)^2+4H_R(w)\leq\xi_a^2B_G^2+B_A^2+4B_H=:C_0,
\]
whence $x_1x_2=w\Binv(w)/[wG_R(w)^2+(y_1-y_2)^2]\geq w\beta_0/C_0$. Because
$0<x_j<x_1+x_2=\xi|G_R(w)|\leq\xi B_G$, dividing by $x_{3-j}$ gives
$x_j\geq\xi\beta_0/(B_GC_0)=\theta_{\rm pair}\xi$ for $j=1,2$, and therefore
$\Rea\lambda_j=-\xi x_j\leq-\theta_{\rm pair}\xi^2$. Reality symmetry~\eqref{eq:reality-symmetry} extends
the same bound to $\xi\in[-\xi_a,0)$. To check $A(0)^2+4H_R(0)>0$, observe that as $w\to0^+$ the roots of
$\zeta^2-(\sqrt w\,G_R+iA)\zeta+(H_R+i\sqrt w\,H_I)=0$ converge to the roots of $\zeta^2-iA(0)\zeta+H_R(0)=0$.
If $A(0)^2+4H_R(0)\leq0$, then at $w=0$ either the two roots have non-zero opposite real parts (impossible
since $x_1,x_2>0$ for $w>0$) or they coincide on the imaginary axis ($y_1(0)=y_2(0)$ with $x_j(0)=0$), in
which case standard Puiseux expansion gives $x_j(w)=O(w^{1/2})$ and $(y_1-y_2)^2=O(w)$, making the
right-hand side of the first line of~\eqref{eq:bilharz-identity} at most $O(w^2)$ and contradicting
$w\Binv(w)\geq\beta_0w$. Hence $A(0)^2+4H_R(0)>0$.

In the symmetric case~\eqref{eq:regularisation}, a nonreal conjugate pair has real part
$\tau(\xi)/2\leq-(g_0/2)\xi^2$, whereas two real roots satisfy $\Delta=\tau^2-4\pi\geq0$ and
\[
 \lambda_{\max}=\frac{2\pi}{\tau-\sqrt\Delta}\leq-\frac{\pi}{|\tau|}=-\frac{H(w)}{|G(w)|}
 \leq-\frac{h_0}{B_G\xi_a^2}\xi^2,
\]
establishing~\eqref{eq:pair-theta}. Finally, at any fixed $\xi>0$, $G_R(\xi^2)>0$ implies $x_1+x_2<0$,
while $\Binv(\xi^2)<0$ implies $x_1x_2<0$ by~\eqref{eq:bilharz-identity}; in either situation at least one
$x_j$ is negative, so $\Rea\lambda_j=-\xi x_j>0$.
\end{proof}

For the reflection-symmetric equation ($\delta=0$), we also use the rescaled critical discriminant
\begin{equation}\label{eq:discriminant}
 D(w)=\frac{(\lambda_1-\lambda_2)^2}{\xi^2}=wG(w)^2-4H(w).
\end{equation}
Negativity of $D(w)$ implies $H(w)>0$ and ensures that the critical eigenvalues form a nonreal conjugate
pair, whereas $D(w)>0$ alongside $G(w)<0$ and $H(w)>0$ characterizes two distinct negative real eigenvalues
(the overdamped regime certified in Theorem~\ref{thm:whitham}(iii)). In the classical-band computer scripts
the function $H$ is denoted by the identifier \texttt{P}.

\begin{proposition}[Completion of the full-Bloch diffusive bound]\label{prop:gap}
Let $(c,V)$ vary continuously in $\R\times W^{1,\infty}_\per(0,2\pi)$ (with continuous $\delta$ and compact
positive $\nu$-range) over a compact parameter set. Suppose that near each parameter a circle $|z|=r_c$
separates the two critical eigenvalues from the rest of $\spec L_\xi$ for real $|\xi|\leq\xi_a$, the
critical pair satisfies $\Rea\lambda\leq-\theta_{\rm pair}\xi^2$ with a locally uniform lower bound
$\theta_{\rm pair}>0$, all complementary eigenvalues satisfy $\Rea z<0$ on $[-\xi_a,\xi_a]$, and all
eigenvalues satisfy $\Rea z<0$ on $\xi_a\leq|\xi|\leq1/2$. Then conditions (D1)--(D3) hold across the
parameter set. In particular, if explicit spectral gaps $\Rea z\leq-\eta_{\rm low}<0$ for complementary
modes on $[0,\xi_a]$ and $\Rea z\leq-\eta_{\rm high}<0$ for all modes on $[\xi_a,1/2]$ are certified at a
given parameter, then (D2) holds with the explicit constant
\begin{equation}\label{eq:explicit-theta}
 \theta=\min\{\theta_{\rm pair},\ 4\eta_{\rm low},\ 4\eta_{\rm high}\}>0.
\end{equation}
\end{proposition}
\begin{proof}
Because $\xi^2\leq1/4$ on $[-1/2,1/2]$, any eigenvalue with $\Rea\lambda\leq-\eta$ satisfies
$\Rea\lambda\leq-4\eta\xi^2$, which immediately gives~\eqref{eq:explicit-theta} when positive shifts
$\eta_{\rm low}$ and $\eta_{\rm high}$ are certified directly. When strict negativity $\Rea z<0$ is
certified over a compact parameter interval without a pre-assigned shift $\eta>0$, let $f\in H^4_\per(0,2\pi)$
be a unit-norm eigenfunction of $L_\xi$ at real $\xi$. Since $D_\xi=\partial_z+i\xi$ is skew-adjoint on
$L^2_\per(0,2\pi)$, the dispersive and convective-speed inner products $\langle f,-\delta D_\xi^3f+cD_\xi f\rangle$
are purely imaginary, and integration by parts yields
\begin{equation}\label{eq:energy}
 \Rea\lambda=-\nu\nrm{D_\xi^2f}_2^2+\nrm{D_\xi f}_2^2-\tfrac12\int_0^{2\pi}V'|f|^2\,dz,
\end{equation}
together with $|\Ima\lambda|\leq|\delta|\nrm{D_\xi^2f}_2\nrm{D_\xi f}_2+(|c|+\nrm V_\infty)\nrm{D_\xi f}_2$.
Using $\nrm{D_\xi f}_2^2\leq\nrm{D_\xi^2f}_2$ for $\nrm f_2=1$, we see that every eigenvalue with
$\Rea\lambda\geq-1$ lies in a fixed compact rectangle of $\C$, uniformly in $\xi\in[-1/2,1/2]$ and across
the compact parameter set. Norm-resolvent continuity of $L_\xi$ on the common $H^4_\per$ domain (restricted
to $\operatorname{ran}(I-\Pi_\xi)$ on $[-\xi_a,\xi_a]$) and compactness therefore yield a uniform gap
$\eta>0$, whence $\theta=\min(\theta_{\rm pair},4\eta)>0$ proves (D2). Finally, the neutral chain
\eqref{eq:jordan} provides two linearly independent generalised eigenvectors at $\xi=0$, and the separated
rank-two Riesz count establishes (D3).
\end{proof}

\section{Explicit spectral enclosures}\label{sec:bounds}
We now derive the finite-dimensional inequalities verified in interval arithmetic and show how they imply
the operator-theoretic hypotheses of Section~\ref{sec:pair}. Fix a Galerkin truncation index $N\geq1$ and
partition $\Z$ into the finite block $\mathcal F=\{|j|\leq N\}$ and infinite tail
$\mathcal T=\Z\setminus\mathcal F$. Suppose the validated profile lies within radius $r$ of a finite
Fourier polynomial $(\bar c,\bar a,\bar b)$ supported on $1\leq k\leq N_a$ in $X_\omega$ or
$X_\omega^{\rm disp}$. Setting $\bar s_k=\bar a_k+i\bar b_k$ ($k\geq1$), $\bar s_{-k}=-\bar a_k+i\bar b_k$,
$\bar s_0=0$, the condition $\omega=1.05>1$ guarantees
\begin{equation}\label{eq:profile-error}
 |c^*-\bar c|\leq r,\qquad
 \sum_{j\in\Z}|s_j-\bar s_j|\leq2r,\qquad
 \sum_{j\in\Z}|\bar s_j|=:2\ell_1(\bar V),
\end{equation}
where $\ell_1(\bar V)=\sum_{k=1}^{N_a}\sqrt{\bar a_k^2+\bar b_k^2}$ (reducing to $\nrm{\bar a}_1$ when
$\bar b=0$). Let $B$ be an arbitrary invertible $(2N+1)\times(2N+1)$ complex matrix, enclose its exact
inverse $Q=B^{-1}$, change coordinates on the finite block via $w_{\mathcal F}=Bc$, and form the
transformed finite matrix $M=Q\bar L_{\mathcal F\mathcal F}B$ (with $c^*$ enclosed in $[\bar c-r,\bar c+r]$
on the diagonal when $\delta\ne0$). Throughout this section finite vectors carry the $\ell^\infty$ norm and
matrices carry the induced maximum row-sum norm.

\subsection{Fourier-tail elimination and Gershgorin row exclusion}
Given a target spectral set $\Omega\subset\C$, choose positive lower bounds $c_j>0$ such that
$|d_j-z|\geq c_j$ for all $z\in\Omega$ and all $j\in\mathcal T$. When $\Omega=\{\Rea z\geq-\eta\}$
($\eta\geq0$) and $\xi$ is real, $\Rea d_j=-\nu\mu_j^4+\mu_j^2$ does not depend on $\delta$ or $c$, so
$c_j=\nu\mu_j^4-\mu_j^2-\eta>0$ is an exact lower bound for every $\delta\in\R$. When
$\Omega=\{|z|\leq\zeta\}$ and $\xi$ may be complex, the triangle inequality yields
\begin{equation}\label{eq:tail-denominator}
 c_j=\nu|\mu_j|^4-|\delta|\,|\mu_j|^3-|\mu_j|^2-(|\bar c|+r)|\mu_j|-\zeta>0,
\end{equation}
which simplifies to $\nu|\mu_j|^4-|\mu_j|^2-\zeta$ when $\delta=\bar c=0$.

\begin{lemma}[Tail contraction]\label{lem:tail}
If
\begin{equation}\label{eq:kappa}
 \kappa=\sup_{j\in\mathcal T}\frac{2|\mu_j|(\ell_1(\bar V)+r)}{c_j}<1,
\end{equation}
then every bounded sequence $w$ solving $(L_\xi-z)w=0$ for $z\in\Omega$ satisfies
\begin{equation}\label{eq:gamma}
 \nrm{w_{\mathcal T}}_\infty\leq\gamma\nrm c_\infty,\qquad
 \gamma=\frac{\nrm B_\infty}{1-\kappa}
 \sup_{j\in\mathcal T}\frac{|\mu_j|}{c_j}
 \left(\sum_{m\in\mathcal F}|\bar s_{j-m}|+2r\right).
\end{equation}
Moreover, the restricted tail operator $(L_\xi-z)_{\mathcal T\mathcal T}$ is invertible for every
$z\in\Omega$, and its inverse depends holomorphically on $z$ in the interior of $\Omega$.
\end{lemma}
\begin{proof}
Dividing the $j$th equation of $(L_\xi-z)w=0$ by $d_j-z$ for $j\in\mathcal T$ and estimating the
convolution using~\eqref{eq:profile-error} and $\nrm{w_{\mathcal F}}_\infty\leq\nrm B_\infty\nrm c_\infty$
gives $|w_j|\leq\kappa\nrm{w_{\mathcal T}}_\infty+(1-\kappa)\gamma\nrm c_\infty$. Taking the supremum over
$j\in\mathcal T$ and absorbing $\kappa\nrm{w_{\mathcal T}}_\infty$ establishes~\eqref{eq:gamma}. On
$\ell^2(\mathcal T)$ the convolution term is a relatively compact perturbation of the invertible diagonal
$(d_j-z)_{j\in\mathcal T}$, so $(L_\xi-z)_{\mathcal T\mathcal T}$ is Fredholm of index zero; injectivity
from $\kappa<1$ implies bounded invertibility, and the resolvent identity gives analyticity in $z$.
\end{proof}

Because $\bar s_k=0$ for $|k|>N_a$, the finite sum $\sum_{m\in\mathcal F}|\bar s_{j-m}|$ vanishes whenever
$|j|>N+N_a$. Since $x\mapsto x/(\nu x^4-|\delta|x^3-x^2-(|\bar c|+r)x-\zeta)$ is strictly decreasing once
its denominator is positive and $3\nu x^3-2|\delta|x^2-x>0$, the infinite suprema in~\eqref{eq:kappa}
and~\eqref{eq:gamma} reduce to finite maxima over $N<|j|\leq N+N_a+1$. For each finite row $i\in\mathcal F$
and any column subset $\mathcal C\subset\mathcal F$, put $b_m^{\mathcal C}=\sum_{k\in\mathcal C}|B_{mk}|$,
$b_\infty^{\mathcal C}=\max_{m\in\mathcal F}b_m^{\mathcal C}$, and define the coupling radii
\begin{align}
 q_i&=\sum_{m\in\mathcal F}|Q_{im}|\,|\mu_m|,&
 \beta_i&=\sum_{m\in\mathcal F}|Q_{im}|\,|\mu_m|
                 \left(\sum_{j\in\mathcal T}|\bar s_{m-j}|+2r\right),\nonumber\\
 E_i&=2r\nrm B_\infty q_i+\beta_i\gamma,&
 \gamma_{\mathcal C}&=\frac1{1-\kappa}\sup_{j\in\mathcal T}\frac{|\mu_j|}{c_j}
 \left(\sum_{m\in\mathcal F}|\bar s_{j-m}|b_m^{\mathcal C}+2r b_\infty^{\mathcal C}\right),\label{eq:row-extra}
\end{align}
together with $E_i^{\mathcal C}=2rb_\infty^{\mathcal C}q_i+\beta_i\gamma_{\mathcal C}$.

\begin{lemma}[Half-plane row exclusion]\label{lem:rows}
Let $\xi$ be real, let $\eta\geq0$, and compute $E_i$ on $\Omega=\{\Rea z\geq-\eta\}$ using
$c_j=\nu\mu_j^4-\mu_j^2-\eta>0$. If
\begin{equation}\label{eq:row-exclusion}
 \Rea M_{ii}+\sum_{k\neq i}|M_{ik}|+E_i<-\eta\qquad(i\in\mathcal F),
\end{equation}
then $L_\xi$ has no spectrum in $\{\Rea z\geq-\eta\}$.
\end{lemma}
\begin{proof}
Suppose $(L_\xi-z)w=0$ with $z\in\Omega$ and $w\ne0$. By Lemma~\ref{lem:tail}, $c$ cannot vanish. At a row
$i\in\mathcal F$ attaining $\nrm c_\infty=|c_i|>0$, the transformed finite equation reads
$(M_{ii}-z)c_i=-\sum_{k\neq i}M_{ik}c_k-e_i$ with $|e_i|\leq E_i\nrm c_\infty$. Dividing by $|c_i|$ gives
$\Rea z-\Rea M_{ii}\leq|M_{ii}-z|\leq\sum_{k\neq i}|M_{ik}|+E_i$, contradicting~\eqref{eq:row-exclusion}.
\end{proof}

\subsection{Cluster counting and Schur-complement moment bounds}\label{sec:moments}
Fix a two-element column set $\mathcal C\subset\mathcal F$ representing the approximate critical subspace
and put $\mathcal O=\mathcal F\setminus\mathcal C$. On the disc $\Omega=\{|z|\leq r_c\}$, define
$r_{\mathcal C}=\max_{i\in\mathcal C}(\sum_{k\in\mathcal F}|M_{ik}|+E_i)$.

\begin{lemma}[Riesz cluster count]\label{lem:count}
If $\kappa<1$, $r_{\mathcal C}<r_c$, and $|M_{ii}|-\sum_{k\neq i}|M_{ik}|-E_i>r_c$ for every $i\in\mathcal O$,
then $L_\xi$ has two eigenvalues (counted with algebraic multiplicity) inside $|z|<r_c$, and both lie in
$|z|\leq r_{\mathcal C}$. If, at real $\xi$, one also verifies $\Rea M_{ii}+\sum_{k\neq i}|M_{ik}|+E_i<-\eta_{\rm low}$
for all $i\in\mathcal O$ together with $r_{\mathcal C}<r_c$ using the half-plane denominator
$c_j=\nu\mu_j^4-\mu_j^2-\eta_{\rm low}>0$, then every eigenvalue of $L_\xi$ outside the counted critical
pair satisfies $\Rea z<-\eta_{\rm low}$.
\end{lemma}
\begin{proof}
In the block coordinates $\operatorname{diag}(B,I)$, decompose the operator into the block-diagonal part
$\mathcal D=\operatorname{diag}(M_{\mathcal C\mathcal C},\operatorname{diag}(M_{\mathcal O\mathcal O}),
\operatorname{diag}(d_{\mathcal T}))$ and remainder $\mathcal E$. Along the linear homotopy
$\mathcal D+s\mathcal E$ ($0\leq s\leq1$), the off-diagonal and tail bounds do not exceed those at $s=1$,
so the maximal-row inequality excludes $|z|=r_c$ from $\spec(\mathcal D+s\mathcal E)$ for every $s\in[0,1]$.
Because $\mathcal E$ has relative bound zero on $H^4_\per$, the Riesz projection on $|z|=r_c$ varies
continuously in operator norm and therefore has constant rank equal to its value two at $s=0$. The
location bound $|z|\leq r_{\mathcal C}$ and the real-frequency half-plane bound follow from the maximal-row
argument as in Lemma~\ref{lem:rows}.
\end{proof}

To enclose $\tau(\xi)$ and $\pi(\xi)$ to high accuracy without shrinking $r_c$, choose an inner contour
radius $0<\rho_A\leq r_c$, evaluate the disc tail bounds on $|z|\leq\rho_A$, write $A_0=M_{\mathcal C\mathcal C}$,
and set
\begin{align}
 \alpha&=\min_{i\in\mathcal O}\left(|M_{ii}|-\rho_A-
                     \sum_{k\in\mathcal O\setminus\{i\}}|M_{ik}|-E_i\right),\qquad
 \varphi=e+bc/\alpha,\nonumber\\
 b&=\max_{i\in\mathcal C}\left(\sum_{k\in\mathcal O}|M_{ik}|+E_i\right),\quad
 c=\max_{i\in\mathcal O}\left(\sum_{k\in\mathcal C}|M_{ik}|+E_i^{\mathcal C}\right),\quad
 e=\max_{i\in\mathcal C}E_i^{\mathcal C}.\label{eq:schur-constants}
\end{align}

\begin{theorem}[Schur-complement moment enclosure]\label{thm:moments}
Suppose Lemma~\ref{lem:tail} holds on $|z|\leq\rho_A$, $\alpha>0$, and
$0\leq\varphi<\rho_A-\nrm{A_0}_\infty$. Then $L_\xi$ has two eigenvalues in $|z|<\rho_A$. Put
$\varepsilon=\varphi/(\rho_A-\nrm{A_0}_\infty)$ and $\mathcal L=-2\log(1-\varepsilon)$. Their sum $\tau$,
product $\pi$, and discriminant $\Delta=\tau^2-4\pi$ satisfy
\begin{align}
 |\tau-\tr A_0|&\leq e_1:=\rho_A\mathcal L,\label{eq:moment-one}\\
 |\pi-\det A_0|&\leq\rho_A^2\mathcal L+|\tr A_0|e_1+\tfrac12e_1^2,\label{eq:moment-det}\\
 |\Delta-\operatorname{disc}A_0|&\leq4\rho_A^2\mathcal L+2|\tr A_0|e_1+e_1^2.\label{eq:moment-disc}
\end{align}
Whenever Lemma~\ref{lem:count} holds on $|z|<r_c$ with $\rho_A\leq r_c$, these two eigenvalues coincide
with the critical pair of $\operatorname{ran}\Pi_\xi$.
\end{theorem}
\begin{proof}
Eliminating the invertible tail $(L_\xi-z)_{\mathcal T\mathcal T}$ (Lemma~\ref{lem:tail}) and then the
strictly diagonally dominant finite block on $\mathcal O$ (whose inverse has $\ell^\infty$ norm bounded by
$1/\alpha$) reduces $(L_\xi-z)w=0$ on $|z|\leq\rho_A$ by analytic block Gaussian elimination to the
$2\times2$ characteristic equation $\det(A_0-zI+\Phi(z))=0$, where $\Phi$ is holomorphic on an open
neighbourhood of $|z|\leq\rho_A$ and satisfies $\nrm{\Phi(z)}_\infty\leq e+bc/\alpha=\varphi$ on the disc.
On $|z|=\rho_A$, the Neumann bound $\nrm{(A_0-zI)^{-1}}_\infty\leq(\rho_A-\nrm{A_0}_\infty)^{-1}$ implies
$\nrm{R(z)}_\infty\leq\varepsilon<1$ for $R(z)=(A_0-zI)^{-1}\Phi(z)$. Rouch\'e's homotopy $A_0-zI+s\Phi(z)$
($s\in[0,1]$) shows that $\det(A_0-zI+\Phi(z))$ has two zeros inside $|z|=\rho_A$, and the power-series
trace $\ell(z)=\tr\log(I+R(z))$ is single-valued along the contour with $|\ell(z)|\leq-2\log(1-\varepsilon)=\mathcal L$.
Applying the argument principle and integrating by parts gives
\[
 \sum_{j=1}^2\lambda_j^m-\tr A_0^m=\frac{1}{2\pi i}\int_{|z|=\rho_A}z^m\ell'(z)\,dz
 =-\frac{m}{2\pi i}\int_{|z|=\rho_A}z^{m-1}\ell(z)\,dz,
\]
whose modulus is bounded by $m\rho_A^m\mathcal L$. Setting $m=1$ gives~\eqref{eq:moment-one}; setting $m=2$
and substituting $2\pi=\tau^2-(\lambda_1^2+\lambda_2^2)$ and $\Delta=2(\lambda_1^2+\lambda_2^2)-\tau^2$,
together with $|\tau^2-(\tr A_0)^2|\leq2|\tr A_0|e_1+e_1^2$, yields~\eqref{eq:moment-det}
and~\eqref{eq:moment-disc}.
\end{proof}

\subsection{Opposite-sector drift cancellation and Cauchy sign chains}\label{sec:cauchy}
Fix $\rho'<\rho$ and put $R=(\rho')^2$. In the symmetric case ($\delta=0$), enclosing $|\tau(\xi)|\leq K_\tau$
and $|\Delta(\xi)|\leq K_\Delta$ along the first-quadrant arc of $|\xi|=\rho'$ yields, by the maximum
principle on $|w|\leq R$, the uniform bounds $|G(w)|\leq K_\tau/R$, $|D(w)|\leq K_\Delta/R$, and
$|H(w)|\leq(K_\tau^2+K_\Delta)/(4R)$.

When $\delta\ne0$, the trace $\tau(\xi)=\xi^2G_R(\xi^2)+i\xi A(\xi^2)$ is dominated on $|\xi|=\rho'$ by
its linear drift $i\xi A(\xi^2)$, so bounding $|\tau|/R$ directly would inflate the bound on $|G_R|$ by a
factor proportional to $|A(0)|/\rho'$. Instead, we use the reality relation
$\tau(-\xi)=\overline{\tau(\bar\xi)}$ from Lemma~\ref{lem:invariants}: for each first-quadrant boundary
sector $\Xi_m$ covering $[0,\pi/2]$ on $|\xi|=\rho'$, we evaluate Theorem~\ref{thm:moments} on both $\Xi_m$
and its complex-conjugate fourth-quadrant sector $\overline{\Xi_m}$ (Figure~\ref{fig:proof-structure}(a)),
forming the exact even and odd combinations
\[
 \xi^2G_R(\xi^2)=\tfrac12\bigl(\tau(\xi)+\overline{\tau(\bar\xi)}\bigr),\qquad
 i\xi A(\xi^2)=\tfrac12\bigl(\tau(\xi)-\overline{\tau(\bar\xi)}\bigr),
\]
and the analogous combinations for $\pi(\xi)$. If $K_{\tau,\rm e},K_{\tau,\rm o},K_{\pi,\rm e},K_{\pi,\rm o}$
denote upper bounds on the moduli of these four half-sums and half-differences across the quarter-circle
cover, then~\eqref{eq:reality-symmetry} extends them to the full circle $|\xi|=\rho'$, and the maximum
principle on $|w|\leq R$ gives
\begin{equation}\label{eq:cauchy-bounds-general}
 B_G=\frac{K_{\tau,\rm e}}{R},\quad B_A=\frac{K_{\tau,\rm o}}{\rho'},\quad
 B_H=\frac{K_{\pi,\rm e}}{R},\quad B_I=\frac{K_{\pi,\rm o}}{(\rho')^3},\quad
 |\Binv(w)|\leq K_{\Binv}:=B_G^2B_H+B_GB_AB_I+B_I^2.
\end{equation}

\Needspace{10\baselineskip}
\begin{lemma}[Cauchy Lipschitz sign propagation]\label{lem:chain}
Let $f$ be holomorphic on an open neighbourhood of $|w|\leq R$, real-valued on $[0,R)$, and bounded by
$|f(w)|\leq K$ on $|w|\leq R$. For $0<w_a<R$, set $M_f=K/(R-w_a)$. Given positive grid points
$0<w_1<\cdots<w_n=w_a$ with certified upper bounds $f(w_i)\leq U_i$, if for some anchor index
$1\leq p\leq n$ one has $U_p+M_fw_p<0$ and $\frac12\{U_i+U_{i+1}+M_f(w_{i+1}-w_i)\}<0$ for every
$p\leq i\leq n-1$, then $\sup_{w\in[0,w_a]}f(w)<0$. Furthermore, at any $w_0\in(0,R)$,
$|f(0)-f(w_0)|\leq\frac{K}{R-w_0}w_0$.
\end{lemma}
\begin{proof}
For each $w\in[0,w_a]$, the closed disc of radius $R-w_a$ centred at $w$ lies inside $|z|\leq R$, so
Cauchy's derivative estimate yields $|f'(w)|\leq K/(R-w_a)=M_f$. Integrating this Lipschitz slope leftward
from $w_p$ covers $[0,w_p]$, while intersecting the two Lipschitz cones from $w_i$ and $w_{i+1}$ bounds
$f$ on $[w_i,w_{i+1}]$ by $\frac12\{U_i+U_{i+1}+M_f(w_{i+1}-w_i)\}$. Taking $w_a=w_0$ gives the final
estimate at $w=0$.
\end{proof}

Applying Lemma~\ref{lem:chain} to $G_R$ and $-\Binv$ (or to $G$ and either $D$ or $-H=(D-wG^2)/4$ at
$\delta=0$) verifies~\eqref{eq:bilharz-bounds} uniformly on $[0,\xi_a^2]$ from evaluations at strictly
positive frequencies $w_i=\xi_i^2>0$ alone, avoiding division by $\xi$ at the origin. The zero-limit
estimate of Lemma~\ref{lem:chain} likewise encloses $G(0;\nu)$, $H(0;\nu)$ and $H_R(0)$ directly from a
single small reference frequency $\xi_0>0$.

\section{Profile validation and continuation gluing}\label{sec:profiles}
\subsection{Radii-polynomial validation in $X_\omega$ and $X_\omega^{\rm disp}$}
For the odd stationary equation~\eqref{eq:profile-map} ($\delta=0$), let $\bar a$ have support in
$1\leq k\leq N_a$, let $J$ denote the $N_a\times N_a$ Jacobian matrix of $F_{\leq N_a}(\bar a;\nu)$, and
define the Newton-like fixed-point operator $T(a)=a-AF(a;\nu)$ on $X_\omega$, where $A$ acts as a numerical
approximate inverse $A_{\rm fin}$ on modes $1\leq k\leq N_a$ and as the exact diagonal inverse
$A_{kk}=(\nu k^4-k^2)^{-1}$ for $k>N_a$. Using the odd convolution inequality
$\sum_{k\geq1}|(s*t)_k|\omega^k\leq2\nrm a_\omega\nrm b_\omega$ and the tail bound
$\mu=(\nu(N_a+1)^3-(N_a+1))^{-1}$ valid whenever $\nu(N_a+1)^2>1$, we obtain the standard radii-polynomial
constants
\begin{align}
 Y&=\nrm{A_{\rm fin}F_{\leq N_a}(\bar a)}_\omega+
       \sum_{N_a<k\leq2N_a}\frac{|F_k(\bar a)|}{\nu k^4-k^2}\omega^k,\qquad
 Z_0=\nrm{I-A_{\rm fin}J},\nonumber\\
 Z_1&=\nrm{|A_{\rm fin}|\zeta}_\omega+2\mu\nrm{\bar a}_\omega,\quad
 \zeta_k=k\max_{N_a-k<j\leq N_a}|\bar a_j|\omega^{-(k+j)},\quad
 Z_2=2\max\{\nrm{A_{\rm fin}\operatorname{diag}(k)},\mu\}.\label{eq:radii-bounds}
\end{align}
To cover a parameter interval $\nu=\nu_c+s$ ($|s|\leq h$) uniformly, we employ the affine Taylor predictor
$\bar a(s)=a^0+s\dot a$. Because $F(a;\nu)$ is affine in $\nu$ and quadratic in $a$, the residual expands
exactly as $F(\bar a(s);\nu_c+s)=F_0+sF_1+s^2F_2$, giving the uniform bound
$Y\leq\sup_{|s|\leq h}\nrm{A_sF_0}_\omega+h\sup_{|s|\leq h}\nrm{A_sF_1}_\omega
+h^2\sup_{|s|\leq h}\nrm{A_sF_2}_\omega$, while $Z_0,Z_1,Z_2$ are enclosed over $s\in[-h,h]$ using
$\mu_{\max}=((\nu_c-h)(N_a+1)^3-(N_a+1))^{-1}$.

For a non-symmetric dispersive travelling wave ($\delta\ne0$), the finite predictor in $X_\omega^{\rm disp}$
collects the $2N_a$ active real unknowns $(a_1,\dots,a_{N_a},c,b_2,\dots,b_{N_a})$ (with $b_1=0$ fixed)
paired with the $2N_a$ finite equations $(F_1^{\sin},\dots,F_{N_a}^{\sin},F_1^{\cos},\dots,F_{N_a}^{\cos})$
of~\eqref{eq:gks-profile-map}. On each tail harmonic $k>N_a$, the linear part
$\bigl(\begin{smallmatrix}\alpha_k&\beta_k\\ -\beta_k&\alpha_k\end{smallmatrix}\bigr)$ is inverted exactly
by $(\alpha_k^2+\beta_k^2)^{-1}\bigl(\begin{smallmatrix}\alpha_k&-\beta_k\\
\beta_k&\alpha_k\end{smallmatrix}\bigr)$ provided $\alpha_k=\nu k^4-k^2>0$. Since
$(|\alpha_k|+|\beta_k|)/(\alpha_k^2+\beta_k^2)\leq\sqrt2/\alpha_k$, replacing $\mu$ by
$\mu_{\rm disp}=\sqrt2(\nu(N_a+1)^3-(N_a+1))^{-1}$ and summing the weighted $\ell^1$ norms over both sine
and cosine components yields rigorous bounds $Y,Z_0,Z_1,Z_2$ on $X_\omega^{\rm disp}$ that incorporate both
quadratic convolution and the bilinear speed-profile derivative $\Delta c\cdot k\,\Delta a_k$.

\begin{lemma}[Contraction and broken reflection symmetry]\label{lem:profile}
If two radii $0<r_0<r_1$ satisfy $p(r_i)=Z_2r_i^2-(1-Z_0-Z_1)r_i+Y<0$ for $i=0,1$, then the profile
equations possess a unique solution in the closed ball $\overline B_{r_1}$ of $X_\omega$ (or
$X_\omega^{\rm disp}$), and that solution lies in $\overline B_{r_0}$. On compact $\nu$-intervals where
these inequalities hold uniformly, the validated solutions form a continuous curve in $X_\omega$. In
$X_\omega^{\rm disp}$, if additionally $|\bar a_1|\omega>r_0$, $|\bar c|>r_0$ and $|\bar b_2|\omega^2>r_0$,
then the true profile is nonconstant and breaks spatial reflection symmetry ($c^*\ne0$ and $b_2^*\ne0$).
\end{lemma}
\begin{proof}
Negativity of $p(r_i)$ implies $Z_0+Z_1+Z_2r_i<1$ and $Y+(Z_0+Z_1+Z_2r_i)r_i<r_i$, so $T$ is a strict
contraction mapping $\overline B_{r_i}$ into itself for $i=0,1$; uniqueness on $\overline B_{r_1}$
identifies the two fixed points, and invertibility of $A$ (from $Z_0<1$ and $\alpha_k>0$ for $k>N_a$)
identifies fixed points of $T$ with zeros of $F$. Continuity on parameter boxes follows by translating the
contraction to a fixed ball about the origin. Finally, $|c^*-\bar c|\leq r_0$ and
$|b_2^*-\bar b_2|\omega^2\leq r_0$ force $c^*\ne0$ and $b_2^*\ne0$.
\end{proof}

\subsection{Branch identification across parameter subdivisions}\label{sec:gluing}
Whenever two validated profile balls on adjacent $\nu$-intervals share an endpoint $\nu_s$ (or a refined
subinterval ball lies inside a parent $\nu$-interval), with respective centres $\bar a_i,\bar a_j$,
existence radius $r_{0,i}$ and uniqueness radius $r_{1,j}$, verifying the strict inclusion
\begin{equation}\label{eq:gluing}
 \nrm{\bar a_i(\nu_s)-\bar a_j(\nu_s)}_\omega+r_{0,i}<r_{1,j}
\end{equation}
places the true solution of the first piece inside the uniqueness ball of the second, forcing both pieces
to represent the same analytic continuation branch. On $[\UnstLoA,\UnstHiB]$, our reference branch consists
of 119 glued Taylor-model profile pieces (archive run \texttt{20261023T140511-1df8e0}). Across the
classical stable band and exterior unstable intervals, the gluing verification links $\GluePieces$ local
profile pieces through $\GlueCount$ adjacent endpoint inclusions and $\SubcellCount$ subinterval
inclusions, and the extension verification likewise glues the window cells on $\mathcal W_-$ and
$\mathcal W_+$, their sub-bracket endpoint cells, and the interior collision cell at $\nu=\CollNu$ to the
same continuation family.

\section{Verification of certificates and proofs of Theorems~\ref{thm:main}, \ref{thm:whitham} and~\ref{thm:dispersive}}\label{sec:application}
All finite matrix inversions, tail constants, Schur-complement error bounds and Cauchy sign chains are
evaluated in 128-bit midpoint-radius ball arithmetic using Arb~\cite{arb}. Floating-point profile
predictors and eigenvector or Schur basis matrices serve solely as exact binary centres and coordinate
changes; every approximation defect is enclosed rigorously within the resulting ball radii. To prevent
interval dependency blow-up on frequency and parameter boxes, the transformed matrix $Q\bar L_{\mathcal F\mathcal F}B$
is evaluated by expanding $\bar L_{\mathcal F\mathcal F}(\xi_c+\Delta\xi,\nu_c+\Delta\nu)$ as an exact
polynomial of degree four in $\Delta\xi$ (and degree one in $\Delta\nu$) prior to multiplying each
coefficient matrix by $Q$ and $B$.

\begin{proposition}[Summary of verified interval inequalities]\label{prop:certificates}
The recorded interval certificates and independent re-verification runs indexed in
Appendix~\ref{app:release} establish the following properties:
\begin{enumerate}[label=(\alph*),leftmargin=*]
\item Across $[\BandLo,\BandHi]$ at $\delta=0$, $\BandBoxes$ coarse $\nu$-intervals form an exact
gap-free partition. On each interval, Taylor-model profile validation ($N_a=32$), complex quarter-disc
cluster counting ($|\xi|\leq0.12$, $r_c=0.5$, $N=12$), low-frequency real half-plane complement exclusion
($[0,0.08]$), Cauchy chains ($G\leq\BandWorstG<0$ together with $D\leq\BandWorstD<0$, or
$-H\leq\BandWorstNegP<0$ on $\BandRulePSubboxes$ refined boxes near $\BandHi$), and mid/high-frequency row
exclusion ($[0.08,1/2]$) all hold. Evaluating~\eqref{eq:pair-theta} over all $\BandBoxes$ boxes gives
$\min\theta_{\rm pair}\geq\BandMinThetaPair$.
\item Across $[\UnstLoA,\UnstLoB]\cup[\UnstHiA,\UnstHiB]$ at $\delta=0$, $\UnstBoxes$ contiguous
$\nu$-intervals certify either an isolated right-half-plane Gershgorin row disc or, on $\EdgeUnstBoxes$
boxes adjacent to $\mathcal W_\pm$, a single-frequency Schur moment enclosure with $G\geq\EdgeUnstMinG>0$
(below $\mathcal W_-$) or $-H\geq\EdgeUnstMinNegP>0$ (above $\mathcal W_+$).
\item On the transition windows $\mathcal W_-$ and $\mathcal W_+$ at $\delta=0$, Taylor-model cells glued
to $[\BandLo,\BandHi]$ pass quarter-disc counting ($|\xi|\leq0.12$), low-frequency half-plane complement
exclusion ($[0,0.1105]$) and high-frequency row exclusion ($[0.11,1/2]$), while the zero-limit formula of
Lemma~\ref{lem:chain} certifies the uniform sign bounds and endpoint brackets of
Theorem~\ref{thm:whitham}(i)--(iii).
\item At the four stable dispersive pairs $(\nu,\delta)$ of Table~\ref{tab:dispersive}, Lemma~\ref{lem:profile}
($N_a=36$), right half-disc cluster counting ($\Rea\xi\geq0$, $|\xi|\leq\rho$, $N=18$), low-frequency
half-plane exclusion ($\eta_{\rm low}=0.05$), opposite-sector boundary bounds~\eqref{eq:cauchy-bounds-general},
Bilharz--Hurwitz Cauchy chains ($G_R<0$ and $-\Binv<0$), and high-frequency row exclusion
($\eta_{\rm high}=3\cdot10^{-4}$, $N=22$) all pass. At $(16/25,1)$ and $(29/50,3/2)$, both an isolated
right-half-plane Gershgorin row disc at $\xi=0.079$ ($N=24$) and single-frequency Bilharz reversal
($G_R<0$, $\Binv<0$ at $\xi=0.02$, $N=20$) are certified.
\end{enumerate}
\end{proposition}
\begin{proof}
Statements (a), (c) and the stable part of (d) are direct evaluations of Lemmas~\ref{lem:tail}--\ref{lem:chain}
and Theorem~\ref{thm:moments}, coupled with exact rational interval-tiling checks on the parameter and
frequency partitions. For the isolated-disc instability certificates in (b) and (d), put
$R_i=\sum_{k\ne i}|M_{ik}|+E_i$ using the disc tail denominator~\eqref{eq:tail-denominator} on
$|z|\leq\zeta$. The verifier checks $\Rea M_{i_0i_0}-R_{i_0}>0$, $|M_{i_0i_0}|+R_{i_0}<\zeta$, and
$|M_{i_0i_0}-M_{kk}|-R_{i_0}-R_k>0$ for all $k\ne i_0$. Choosing $\varepsilon>0$ small enough that the
circle $\Gamma=\{|z-M_{i_0i_0}|=R_{i_0}+\varepsilon\}$ lies in $\{|z|<\zeta,\ \Rea z>0\}$ and remains
disjoint from all other closed row discs, the homotopy $\mathcal D+s\mathcal E$ ($0\leq s\leq1$) from the
diagonal operator $\mathcal D=\operatorname{diag}((M_{jj})_{j\in\mathcal F},(d_j)_{j\in\mathcal T})$
preserves invertibility on $\Gamma$ and therefore encloses a single eigenvalue of $L_\xi$ inside $\Gamma$,
with $\Rea\lambda>\Rea M_{i_0i_0}-R_{i_0}>0$. The single-frequency moment instability tests follow from
Theorem~\ref{thm:moments} and Theorem~\ref{thm:pair}(iii). Representative certified bounds are summarized
in Tables~\ref{tab:dispersive} and~\ref{tab:certificates}.
\end{proof}

\begin{table}[htbp]
\centering\small
\begin{tabular}{>{\raggedright\arraybackslash}p{0.31\linewidth}>{\raggedright\arraybackslash}p{0.23\linewidth}>{\raggedright\arraybackslash}p{0.36\linewidth}}
\toprule
Certificate family & Partition size & Representative certified bound\\
\midrule
Classical stable band ($\delta=0$) & $\BandBoxes$ coarse $\nu$-boxes & $G\leq\BandWorstG$, $\theta_{\rm pair}\geq\BandMinThetaPair$\\
Discriminant / determinant chains & interior / $\BandRulePSubboxes$ upper boxes & $D\leq\BandWorstD$ or $-H\leq\BandWorstNegP$\\
Exterior instability ($\delta=0$) & $\UnstBoxes$ $\nu$-boxes & $\Rea\lambda\geq\UnstMinReLow$ (low), $\UnstMinReHigh$ (high)\\
Near-window instability ($\delta=0$) & $\EdgeUnstBoxes$ $\nu$-boxes & $G\geq\EdgeUnstMinG$ or $-H\geq\EdgeUnstMinNegP$\\
Window zero brackets ($\mathcal W_\pm$) & width $\NuMinusStarWidth$ each & $G(0;\nu_-^*)=0$, $H(0;\nu_+^*)=0$\\
Dispersive waves ($\delta>0$) & 4 stable, 2 unstable pairs & $\theta\geq\GksRescuedTheta$ or $\Rea\lambda\geq\GksReentUnstReLo$\\
\bottomrule
\end{tabular}
\caption{Summary of interval certificate families (Appendix~\ref{app:release}). Infinite Fourier tails are
bounded analytically in every certificate.}
\label{tab:certificates}
\end{table}

\begin{figure}[htbp]
\centering\includegraphics[width=\linewidth]{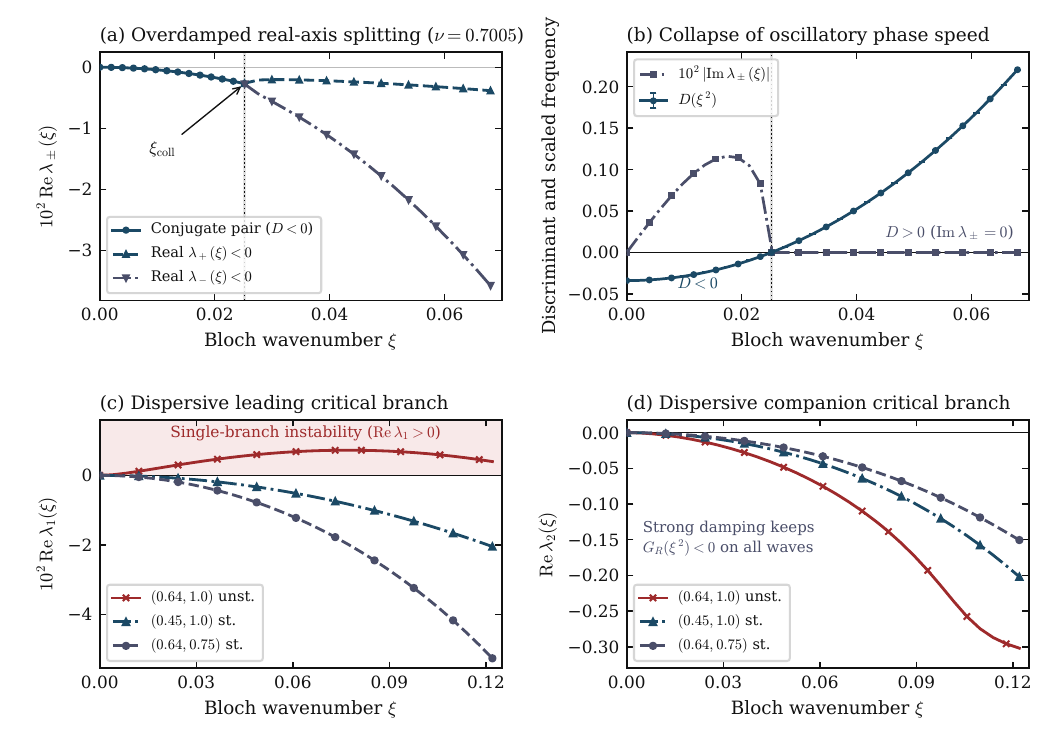}
\caption{Certified Bloch critical-pair trajectories from recorded interval enclosures. Panels~(a) and~(b)
track the interior overdamped spectral collision at $\nu=\CollNu$, $\delta=0$
(Theorem~\ref{thm:whitham}(iii)): as $D(\xi^2)$ crosses zero inside the certified bracket
$\xi_{\rm coll}\in[\CollXiBracketLo,\CollXiBracketHi]$ (vertical dotted line), the conjugate phase speed
collapses to zero and $\Rea\lambda_\pm(\xi)$ bifurcates into two negative real modes
$\lambda_-(\xi)<\lambda_+(\xi)<0$. Panels~(c) and~(d) plot certified isolated-disc enclosures of the
leading branch $\Rea\lambda_1(\xi)$ and companion branch $\Rea\lambda_2(\xi)$ for the dispersive waves at
$(0.64,1.0)$, $(0.45,1.0)$ and $(0.64,0.75)$ (Theorem~\ref{thm:dispersive}), contrasting single-branch
destabilisation at $(0.64,1.0)$ against uniform diffusive decay in the transonic waves $(0.45,1.0)$ and
$(0.64,0.75)$.}
\label{fig:spectral-mechanisms}
\end{figure}

Figure~\ref{fig:spectral-mechanisms} displays certified pointwise enclosures of the critical Bloch
branches across real wavenumbers $\xi>0$, illustrating the two low-frequency spectral mechanisms analyzed in
Theorems~\ref{thm:whitham}(iii) and~\ref{thm:dispersive}(i)--(ii). At $\nu=\CollNu$, $\delta=0$
(Figure~\ref{fig:spectral-mechanisms}(a,b)), Schur-moment enclosures narrow the interior collision
wavenumber to the certified bracket $\xi_{\rm coll}\in[\CollXiBracketLo,\CollXiBracketHi]$ of width
$2.0\cdot 10^{-5}$: for $0<\xi\leq\CollXiBracketLo$ one has $D(\xi^2)<0$ and a complex-conjugate travelling
pair, whereas for $\xi\geq\CollXiBracketHi$ the oscillatory frequency vanishes and the pair splits along
the negative real axis into two distinct overdamped modes $\lambda_-(\xi)<\lambda_+(\xi)<0$. For
dispersive travelling waves at $\delta>0$ (Figure~\ref{fig:spectral-mechanisms}(c,d)), isolated
infinite-dimensional Gershgorin enclosures ($N=24$, $\zeta=6$) resolve the leading and companion critical
branches separately across $\xi\in[0.004,0.122]$, showing how at $(0.64,1.0)$ the leading branch
$\Rea\lambda_1(\xi)$ arches strictly into $\{\Rea z>0\}$ while the companion branch $\Rea\lambda_2(\xi)$
plunges deeply negative and keeps the trace $G_R(\xi^2)<0$ strongly damping throughout.

\begin{proof}[Proof of Theorems~\ref{thm:main}, \ref{thm:whitham} and~\ref{thm:dispersive}]
For Theorem~\ref{thm:main}(i) and Theorem~\ref{thm:dispersive}(i), Lemma~\ref{lem:profile} and the gluing
inclusions~\eqref{eq:gluing} establish the real-analytic periodic profiles and their symmetry properties.
Proposition~\ref{prop:certificates}(a,d) separates a rank-two Riesz subspace inside $|z|=r_c$ throughout
$|\xi|\leq\rho$ (via~\eqref{eq:symmetries} at $\delta=0$ and~\eqref{eq:reality-symmetry} at $\delta>0$),
and the Galilean chain~\eqref{eq:jordan} forces $z=0$ to have algebraic multiplicity two at $\xi=0$.
Lemma~\ref{lem:invariants} and Theorem~\ref{thm:pair}(ii) then yield $\Rea\lambda\leq-\theta_{\rm pair}\xi^2$
for $|\xi|\leq\xi_a$, while Lemma~\ref{lem:count} (half-plane mode) and Lemma~\ref{lem:rows} exclude all
other spectrum from $\{\Rea z\geq0\}$ across $[-1/2,1/2]$. Proposition~\ref{prop:gap} completes
(D1)--(D3), giving the explicit full-Bloch decay constant $\theta\geq\GksRescuedTheta$ in
Theorem~\ref{thm:dispersive}(i) via~\eqref{eq:explicit-theta}; at the classical midpoint $\nu=16/25$,
$\delta=0$, the dedicated point certificate further yields $\theta_{\rm pair}\geq\PointTheta$ on
$|\xi|\leq\XiA$.

For the instability assertions of Theorem~\ref{thm:main}(ii) and Theorem~\ref{thm:dispersive}(ii),
Proposition~\ref{prop:certificates}(b,d) yields at some real $\xi\in(0,1/2]$ an eigenfunction
$P\in H^4_\per(0,2\pi)$ of $L_\xi$ with eigenvalue $\lambda$ satisfying $\Rea\lambda>0$. Let
$W(z)=e^{i\xi z}P(z)$ be the corresponding Bloch wave on $\R$, fix a smooth cutoff $\chi\in C_c^\infty(\R)$
equal to $1$ on $[-1,1]$, and set $w_n(z)=\chi(z/n)W(z)\in H^4(\R)$. As $n\to\infty$, one has
$\nrm{w_n}_{L^2(\R)}\sim c_0n^{1/2}$ with $c_0>0$, whereas differentiating the product shows that every
commutator term in $(L-\lambda)w_n$ carries at least one derivative of $\chi(z/n)$ and hence has $L^2(\R)$
norm $O(n^{-1/2})$. Normalising $w_n/\nrm{w_n}_{L^2(\R)}$ produces a Weyl sequence for the full-line
linearised operator $L$ at $\lambda$, proving $\lambda\in\spec_{L^2(\R)}L$.

For Theorem~\ref{thm:whitham}, Proposition~\ref{prop:certificates}(c) certifies uniform Riesz separation on
$|z|=0.5$ across $\mathcal W_\pm\times\{|\xi|\leq0.12\}$ and strict negativity $\Rea z<0$ of all
complementary Bloch eigenvalues across $\mathcal W_\pm\times[-1/2,1/2]$. Since $(\nu,\xi)\mapsto L_{\nu,\xi}$
is norm-continuous in $\nu$ and holomorphic in $\xi$ as a map from $H^4_\per$ to $L^2_\per$, the resolvent
$(z-L_{\nu,\xi})^{-1}$ is jointly continuous on $\mathcal W_\pm\times\{|\xi|=\rho'\}\times\{|z|=0.5\}$.
Consequently, the Cauchy integrals
\[
 G(0;\nu)=\frac{1}{2\pi i}\int_{|\xi|=\rho'}\frac{\tau(\nu,\xi)}{\xi^3}\,d\xi,\qquad
 H(0;\nu)=\frac{1}{2\pi i}\int_{|\xi|=\rho'}\frac{\pi(\nu,\xi)}{\xi^3}\,d\xi
\]
define continuous real-valued functions on $\mathcal W_-$ and $\mathcal W_+$. Applying the intermediate
value theorem to the opposite-sign enclosures at $\NuMinusStarLo$, $\NuMinusStarHi$ and at
$\NuPlusStarLo$, $\NuPlusStarHi$ proves parts (i) and (ii); applying it to the analytic function
$w\mapsto D(w;\CollNu)$ on $[0,\CollXiSplit^2]$ proves part (iii).
\end{proof}

\section{Nonlinear modulational stability}\label{sec:nonlinear}
We next verify the structural hypotheses of the nonlinear stability theorem of Barker, Johnson, Noble,
Rodrigues and Zumbrun~\cite[Theorem~1.1]{bjnrz} for arbitrary dispersion $\delta\in\R$, covering both the
classical band of Theorem~\ref{thm:main}(i) and the dispersive travelling waves of
Theorem~\ref{thm:dispersive}(i).

\Needspace{12\baselineskip}
\begin{lemma}[Profile nondegeneracy for arbitrary $\delta\in\R$]\label{lem:profile-nondegeneracy}
Let $V$ be a smooth nonconstant $T$-periodic solution ($T=2\pi$) of the integrated profile
equation~\eqref{eq:integrated-ode} with $\nu>0$ and $\delta,c\in\R$. If $z=0$ has algebraic multiplicity
two for $L_0=-D_0\mathcal A_0$, then
\begin{equation}\label{eq:kernel-range}
 \ker L_0=\operatorname{span}\{V'\},\qquad
 \operatorname{ran}L_0=L^2_{\per,0}(0,T),\qquad
 \ker L_0^*=\operatorname{span}\{1\},
\end{equation}
where $L^2_{\per,0}(0,T)$ denotes the subspace of $T$-periodic square-integrable functions of zero mean,
and the orbit-closure map $\mathcal H(X,b,c,Q)=(W,W',W'')(X;b,c,Q)-b$ ($b\in\R^3$) of the third-order ODE
$\nu W'''+\delta W''+W'-cW+\tfrac12W^2=Q$ has Jacobian of rank three with respect to $(b,Q)$ at
$(X,W)=(T,V)$.
\end{lemma}
\begin{proof}
The Galilean chain~\eqref{eq:jordan} together with algebraic multiplicity two implies that the generalised
zero eigenspace of $L_0$ equals $\operatorname{span}\{V',1\}$ and $\ker L_0=\operatorname{span}\{V'\}$.
Viewed as a bounded operator from $H^4_\per(0,T)$ to $L^2_\per(0,T)$, $L_0$ is a compact perturbation of
the invertible operator $-\nu\partial_z^4-I$ and is therefore Fredholm of index zero. Its range has
codimension one and is contained in $L^2_{\per,0}(0,T)$ because $L_0=-\partial_z\mathcal A_0$ is a total
derivative, which proves $\operatorname{ran}L_0=L^2_{\per,0}(0,T)$ and hence $\ker L_0^*=\operatorname{span}\{1\}$.

At fixed $(c,Q)$, linearising~\eqref{eq:integrated-ode} yields the third-order variational operator
$\mathcal A_0=\nu\partial_z^3+\delta\partial_z^2+\partial_z-c+V$. Every $T$-periodic solution of
$\mathcal A_0w=0$ satisfies $L_0w=-\partial_z\mathcal A_0w=0$ and thus belongs to $\operatorname{span}\{V'\}$;
conversely $\mathcal A_0V'=0$, so $\ker\mathcal A_0=\operatorname{span}\{V'\}$. Furthermore, the
inhomogeneous equation $\mathcal A_0w=1$ admits no $T$-periodic solution, since applying $-\partial_z$
would give $L_0w=0$, forcing $w\in\ker L_0=\ker\mathcal A_0$ and yielding the contradiction $0=1$.

Let $\Phi(T)\in\R^{3\times3}$ denote the monodromy matrix of the first-order system associated with
$\mathcal A_0w=0$ in coordinates $(w,w',w'')$. Because $T$-periodic solutions are in bijection with
$\ker(\Phi(T)-I)$, we have $\dim\ker(\Phi(T)-I)=1$ and hence $\operatorname{rank}(\Phi(T)-I)=2$. Let $w_p$
solve $\mathcal A_0w_p=1$ with initial value $(w_p,w_p',w_p'')(0)=0$, and set
$r=(w_p,w_p',w_p'')(T)=\partial_Q\mathcal H(T,b_0,c,Q)$. If $r$ belonged to $\operatorname{ran}(\Phi(T)-I)$,
subtracting a solution of $\mathcal A_0w=0$ with matching jump at $z=T$ would produce a $T$-periodic
solution of $\mathcal A_0w=1$, which is impossible. Since $\partial_b\mathcal H=\Phi(T)-I$, we conclude
that $\operatorname{rank}[\Phi(T)-I\mid r]=3$.
\end{proof}

\Needspace{12\baselineskip}
\begin{corollary}[Nonlinear modulational stability]\label{cor:nonlinear}
Let $(\nu,\delta)$ belong either to $[\BandLo,\BandHi]\times\{0\}$ (Theorem~\ref{thm:main}(i)) or to the
four diffusively stable dispersive parameter pairs of Theorem~\ref{thm:dispersive}(i), and let
$v_{\nu,\delta}(y,t)=V(y-c^*t)$ denote the corresponding validated periodic wave (writing $t$ for
$\widetilde t$, with $c^*=0$ when $\delta=0$). Fix an integer $K\geq5$. There exist positive constants
$\varepsilon_{\nu,\delta}$ and $C_{\nu,\delta}$ such that every real initial perturbation $\widetilde v_0$
with
\[
 E_0=\nrm{\widetilde v_0-V}_{L^1(\R)}+\nrm{\widetilde v_0-V}_{H^K(\R)}\leq\varepsilon_{\nu,\delta}
\]
generates a global solution $\widetilde v(y,t)$ of~\eqref{eq:scaled} and a smooth phase modulation
$\psi(\cdot,t)\in W^{K,\infty}(\R)$ satisfying, for all $t\geq0$ and all $2\leq p\leq\infty$,
\begin{align}
 \nrm{\widetilde v(\cdot-c^*t+\psi(\cdot,t),t)-V}_{L^p(\R)}
 +\nrm{(\psi_y,\psi_t)(\cdot,t)}_{L^p(\R)}
 &\leq C_{\nu,\delta}E_0(1+t)^{-\frac12(1-1/p)},\label{eq:nonlinear-lp}\\
 \nrm{\psi(\cdot,t)}_{L^\infty(\R)}
 +\nrm{\widetilde v(\cdot-c^*t,t)-V}_{L^\infty(\R)}
 &\leq C_{\nu,\delta}E_0.\label{eq:nonlinear-bounded}
\end{align}
\end{corollary}
\begin{proof}
We check conditions (H1)--(H4) and (D1)--(D3) of~\cite[Theorem~1.1]{bjnrz}. Smoothness of the quadratic
flux $f(u)=u^2/2$ gives (H1); Lemma~\ref{lem:profile-nondegeneracy} establishes the three-parameter
profile manifold hypothesis (H2) and the Jordan-chain hypothesis (H4); Theorems~\ref{thm:main}(i)
and~\ref{thm:dispersive}(i) establish (D1)--(D3). For the distinct group-velocity hypothesis (H3), setting
$\lambda=\xi\zeta$ in $\lambda^2-\tau(\xi)\lambda+\pi(\xi)=0$ yields at $\xi=0$ the limiting polynomial
$\zeta^2-iA(0)\zeta+H_R(0)=0$. By Theorem~\ref{thm:pair}(ii), the certified signs $G_R<0$ and $\Binv>0$
force $A(0)^2+4H_R(0)>0$ (including in the co-propagating regime $H_R(0)<0$, where $A(0)^2>4|H_R(0)|$).
The implicit function theorem therefore produces two distinct real Whitham speeds
$a_\pm=-(A(0)\pm\sqrt{A(0)^2+4H_R(0)})/2$ in $\lambda_\pm(\xi)=-ia_\pm\xi+O(\xi^2)$, verifying (H3).

To match the unit-period normalisation of~\cite[eq.~(1.1)]{bjnrz}, set $T=2\pi$ and introduce
$y=Tx$, $t=T^4s/\nu$ and $v(y,t)=(\nu/T^3)U(x,s)$. The rescaled wave $U$ has period $1$ and solves
$U_s+U_{xxxx}+(\delta T/\nu)U_{xxx}+(T^2/\nu)U_{xx}+UU_x=0$ with positive anti-diffusion coefficient
$T^2/\nu>0$ and dispersion parameter $\delta T/\nu\in\R$. Because these invertible linear scalings preserve
all spectral and rank conditions up to positive multipliers, applying~\cite[Theorem~1.1]{bjnrz} and
returning to $(y,t)$ yields~\eqref{eq:nonlinear-lp}--\eqref{eq:nonlinear-bounded}.
\end{proof}

\section{Discussion, conclusions and open problems}\label{sec:discussion}
Taken together, Theorems~\ref{thm:main}, \ref{thm:whitham} and~\ref{thm:dispersive} and
Corollary~\ref{cor:nonlinear} resolve at fixed finite parameters the full-line spectral and nonlinear
modulational stability question posed for periodic waves of the generalized Kuramoto--Sivashinsky equation
in~\cite{bjnrz,barkerjungzumbrun2018}. Beyond the concrete parameter intervals and dispersive regimes
certified here, the analytical core of Section~\ref{sec:pair} furnishes a general computer-assisted
framework for periodic travelling waves of dissipative conservation laws without spatial parity. Indeed,
the second-order determinant vanishing $\pi'(0)=0$ of Lemma~\ref{lem:invariants}, the unified
Bilharz--Hurwitz criterion $(G_R<0,\ \Binv>0)$ of Theorem~\ref{thm:pair}, and the opposite-sector Cauchy
drift cancellation of Section~\ref{sec:cauchy} use only three structural ingredients: a conservation-law
divergence factorisation $L_\xi=-D_\xi\mathcal A_\xi$, a length-two neutral Jordan chain at $\xi=0$, and
physical reality symmetry $L_{-\bar\xi}\bar w=\overline{L_\xi w}$ on a compact-resolvent operator family.
These structural properties are shared by viscous conservation laws, thin-film roll-wave models and
reaction--diffusion--advection systems coupled to conservation laws~\cite{johnsonzumbrun2010,jnrz2014,
sukhtayev2016,wheelerzumbrun2025}, enabling rigorous full-Bloch certificates in finite-amplitude regimes
where neither reflection symmetry nor singular integrable limits are available.

For the classical dispersionless equation ($\delta=0$), translating our $\nu$-intervals into the
alternative parameterisations $q=\sqrt\nu$ and $\eta=1-\nu$ places the lower transition window
$\mathcal W_-$ inside $q\in\EdgeLowQ$ ($\eta\in[1-\BandLo,1-\UnstLoB]$), in close agreement with the
numerical Eckhaus-type threshold $q\approx0.7663$ computed in~\cite{elginwu1996,bjnrz} while replacing the
early asymptotic estimates of~\cite{fst1986} by a rigorous full-Bloch enclosure with uniform decay constant
$\theta_{\rm pair}\geq\BandMinThetaPair$. Across the boundary windows $\mathcal W_-$ and $\mathcal W_+$,
Theorem~\ref{thm:whitham} rigorously separates the two distinct long-wave breakdown mechanisms of
conserved cellular patterns. Near the lower edge $\mathcal W_-$, Whitham hyperbolicity remains uniformly
intact ($H(0;\nu)\geq\WinLoMinHZero>0$) while the effective eddy diffusivity $-G(0;\nu)/2$ reverses sign
inside $(\NuMinusStarLo,\NuMinusStarHi)$ of width $\NuMinusStarWidth$. As $\nu$ increases across the
interior of the stable band toward $\mathcal W_+$, the complex-conjugate critical pair first undergoes an
overdamped pitchfork collision on the negative real axis (enclosed at $\nu=\CollNu$ within
$\xi_{\rm coll}\in[\CollXiBracketLo,\CollXiBracketHi]$, Figure~\ref{fig:spectral-mechanisms}(a,b)), after
which the trace remains strongly damping ($G(0;\nu)\leq\WinHiMaxGZero<0$) while $H(0;\nu)$ crosses zero
inside $(\NuPlusStarLo,\NuPlusStarHi)$ as the slower real modulation branch approaches the origin.

When third-order dispersion is introduced ($\delta\ne0$), Theorem~\ref{thm:dispersive} shows that broken
reflection symmetry reshapes the stability balloon through asymmetric coupling between the two modulation
modes rather than through a uniform shift of the classical band. In longer spatial cells ($\nu=0.45$, where
the odd stationary wave at $\delta=0$ is unstable because long-wave anti-diffusion overwhelms fourth-order
dissipation), dispersion steepens the profile into an asymmetric left-travelling wave
(Figure~\ref{fig:dispersive}(b)) and transfers energy to strongly damped higher harmonics, restoring
positive diffusivity along both critical branches ($\theta\geq\GksRescuedTheta$) in accordance with
dispersive stabilisation observed in Kawahara and thin-film models~\cite{kawahara1972,barnepomnyashchy1995,
simbawa2010}. At shorter wavelengths ($\nu=0.64$ and $\nu=0.58$), however, dispersive phase lag between
mean-level transport and phase translation channels damping heavily into the companion branch
(Figure~\ref{fig:spectral-mechanisms}(d)) while driving the leading branch diffusivity negative
($b_1<0<b_2$, Figure~\ref{fig:spectral-mechanisms}(c)). Because the total trace $G_R(\xi^2)=-(b_1+b_2)+O(\xi^2)$
becomes even more strongly negative during this transition, trace bounds cannot detect the instability; the
Bilharz invariant $\Binv$ captures the exact single-branch sign reversal and explains both the complete
stability inversion between $\nu=0.45$ and $\nu=0.64$ at $\delta=1$ and the re-entrant sequence
unstable $\to$ stable $\to$ unstable along $\delta\in\{0,1/2,3/2\}$ at $\nu=0.58$. Equally important,
our certificates at $(0.64,0.75)$ and $(0.45,1.0)$ show that crossing the transonic locus $H_R(0)=0$ into
the co-propagating regime $H_R(0)<0$ triggers no instability: $H_R(0)=-a_1a_2$ merely records the sign of
the Whitham characteristic speeds relative to the carrier wave, whereas the Doppler-invariant combination
$\Binv(0)=(a_1-a_2)^2b_1b_2$ remains strictly positive via cubic dispersive coupling.

Several concrete mathematical problems remain open and delineate the boundaries of our results. First, the
radii-polynomial contractions in $X_\omega$ and $X_\omega^{\rm disp}$ certify existence, broken reflection
symmetry and local uniqueness along the validated continuation branch and discrete dispersive waves, rather
than a global classification of all multi-pulse or secondary periodic branches of~\eqref{eq:scaled}
(compare the fixed-period bifurcation studies~\cite{arioli2010,wilczak2020}). Second, although
Theorem~\ref{thm:whitham} brackets zeros $\nu_-^*$ and $\nu_+^*$ of $G(0;\nu)$ and $H(0;\nu)$ to width
$\NuMinusStarWidth$ and excludes non-critical eigenvalues from $\{\Rea z\geq0\}$ throughout $\mathcal W_-$
and $\mathcal W_+$, proving that $\partial\mathcal S$ consists of exactly two simple boundary points
requires enclosing the transversality derivatives $\partial_\nu G(0;\nu)$ and $\partial_\nu H(0;\nu)$
together with the quartic Bloch Taylor coefficient at the zero crossings. Third, extending the six
validated dispersive regimes of Theorem~\ref{thm:dispersive} to two-parameter Taylor-model coverings of
the $(\nu,\delta)$-plane would yield certified stability curves $\Binv(0;\nu,\delta)=0$ and transonic loci
$H_R(0;\nu,\delta)=0$ bridging finite dispersion to the singular KdV roll-wave limit
$\delta/\sqrt\nu\to\infty$ treated by Barker~\cite{barker2014}. Fourth, the nonlinear decay constants
$\varepsilon_{\nu,\delta}$ and $C_{\nu,\delta}$ deduced in Corollary~\ref{cor:nonlinear} from~\cite{bjnrz}
are existential and are not claimed to remain uniform up to $\mathcal W_\pm$; deriving explicit
computer-assisted nonlinear perturbation thresholds and proving nonlinear orbital instability on the
certified spectrally unstable regimes remain natural directions for future investigation.

\section{Independent verification and partial formalisation}\label{sec:verification}
Every numerical constant printed in this paper is generated automatically with directed outward rounding
from the recorded interval outputs into \texttt{numbers.tex}. Alongside the primary Arb~\cite{arb}
certificate programs, we wrote an independent verification program directly from the mathematical formulas
of Sections~\ref{sec:pair}--\ref{sec:profiles}, sharing no code with the search implementation. From the
stored rational interval partitions and approximate Fourier predictors alone, this independent program
recomputes all profile radii polynomials, matrix inverses, degree-four Taylor-model Bloch enclosures,
Schur-complement moments, Bilharz--Hurwitz Cauchy chains, exact domain tilings and continuation gluings,
performs secondary spot checks in \texttt{mpmath} interval arithmetic, and confirms that perturbed or
mode-swapped negative controls are rejected.

Selected finite-dimensional row, cluster and Cauchy-chain estimates have also been formalised in the Lean~4
theorem prover without unproved axioms. Table~\ref{tab:lean} records the division of labour between those
formalised finite inequalities, symbolic polynomial checks, interval-arithmetic evaluations, and the
written functional-analytic proofs.

\begin{table}[ht]
\centering\small
\begin{tabular}{>{\raggedright\arraybackslash}p{0.44\linewidth}>{\raggedright\arraybackslash}p{0.46\linewidth}}
\toprule
Component of the proof & Verification method\\
\midrule
Tail, row and cluster-location inequalities & abstract finite estimates formalised in Lean~4; evaluated in Arb\\
Cauchy Lipschitz sign-chain lemma & abstract chain inequality formalised in Lean~4; evaluated in Arb\\
Bilharz--Hurwitz polynomial identities & checked symbolically in exact polynomial arithmetic; evaluated in Arb and \texttt{mpmath}\\
Riesz projection rank and analytic Schur reduction & written operator-theoretic proofs; moments recomputed by independent verifier\\
Monodromy rank-three lemma and BJNRZ scaling & written analytical proofs; flux and scaling algebra checked numerically\\
Connection from JSON certificate files to Lean~4 & not formalised (relies on CPython, Arb/\texttt{mpmath}, and the independent verifier)\\
\bottomrule
\end{tabular}
\caption{Verification layers across the analytical, interval-arithmetic and formalised parts of the proof.}
\label{tab:lean}
\end{table}

\FloatBarrier
\appendix
\section{Index of interval certificates and reproduction}\label{app:release}
\begin{figure}[p]
\centering\includegraphics[width=\linewidth]{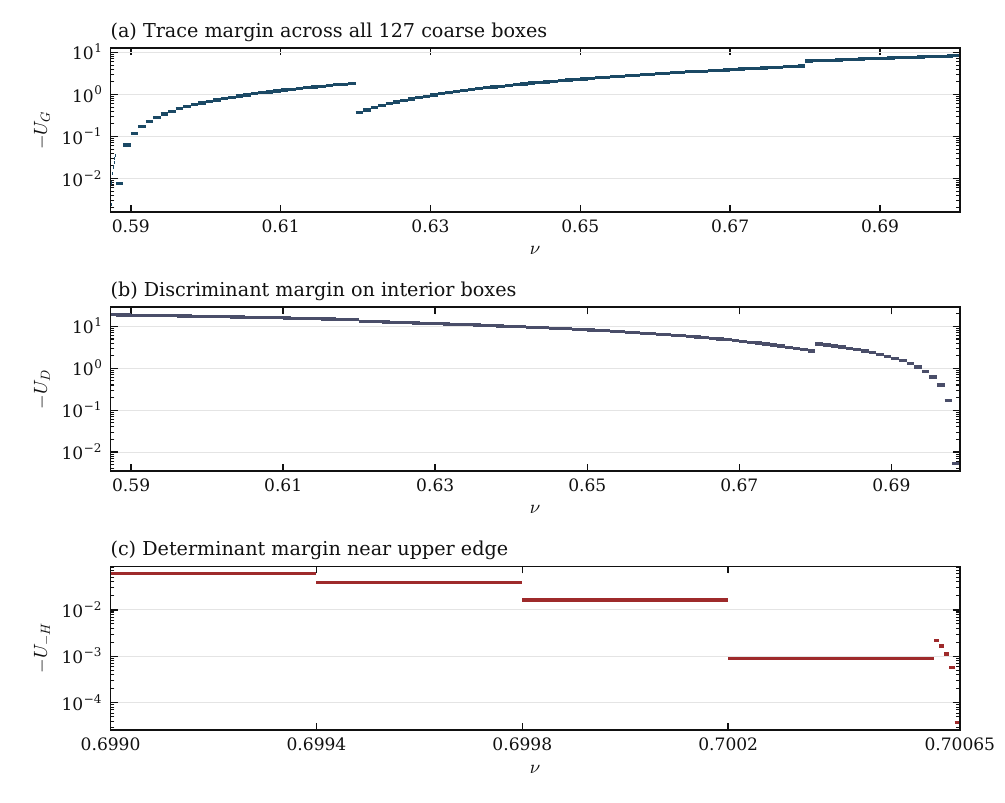}
\caption{Certified low-frequency sign margins across the $\BandBoxes$ coarse parameter boxes tiling
$[\BandLo,\BandHi]$ at $\delta=0$. Panel~(a) plots $-U_G>0$, where $G(w)\leq U_G<0$ uniformly on the
certified low-frequency interval of each box; panel~(b) plots $-U_D>0$ on the interior boxes certified via
$D(w)\leq U_D<0$; panel~(c) enlarges the nine upper-edge coarse boxes certified via the determinant
condition $-H(w)\leq U_{-H}<0$. Horizontal segments represent uniform bounds on individual parameter boxes
rather than point evaluations of $G(0)$ or $H(0)$, so discrete jumps occur where predictor degree or
subdivision width changes.}
\label{fig:certificate-margins}
\end{figure}

All run manifests, input predictions, script hashes and output JSON certificates are archived in the
companion reproducibility directory and indexed in \path{paper/REPRODUCIBILITY.md} and
\texttt{paper/certificate-map.json}. Rebuilding the tables, macros and vector figures reads only these
archived certificate files and performs no floating-point PDE solves. The table below maps each certified
regime of Theorems~\ref{thm:main}--\ref{thm:dispersive} to its primary search run and independent
verification run (identified by their six-character archive suffixes):
\begin{center}\small
\begin{tabular}{>{\raggedright\arraybackslash}p{0.40\linewidth}>{\raggedright\arraybackslash}p{0.27\linewidth}>{\raggedright\arraybackslash}p{0.24\linewidth}}
\toprule
Certified parameter set & Primary certificate run & Independent verifier run\\
\midrule
$\nu\in[0.5873,0.588]$ ($\delta=0$) & \texttt{4109cf} & \texttt{4c7565}, \texttt{a1bbc3}\\
$\nu\in[0.588,0.620]$ ($\delta=0$) & \texttt{99c8ca} & \texttt{cd10de}\\
$\nu\in[0.620,0.680]$ ($\delta=0$) & \texttt{2232b8} & \texttt{cd10de}\\
$\nu\in[0.680,0.699]$ ($\delta=0$) & \texttt{aa6322} & \texttt{cd10de}\\
$\nu\in[0.699,0.7006]$ ($\delta=0$) & \texttt{9e3958} & \texttt{43546e}\\
$\nu\in[0.7006,0.70065]$ ($\delta=0$) & \texttt{3d8bcc} & \texttt{d1ed3f}\\
Classical exterior instability ($\delta=0$) & \texttt{768fd2}, \texttt{b255d3}, \texttt{e5e2a1}, \texttt{411826} & \texttt{670733}, \texttt{1ae3f7}\\
Classical continuation gluing ($\delta=0$) & \texttt{8a411b} & \texttt{670733}, \texttt{1ae3f7}, \texttt{cd10de}\\
Point bound at $\nu=16/25$ ($\delta=0$) & \texttt{656629}, \texttt{042d45} & \texttt{a900b9}, \texttt{0dad3a}, \texttt{10b07d}\\
Whitham brackets, collision and dispersive waves & \texttt{e9c758} & \texttt{619c99}\\
Critical-pair spectral trajectories (Fig.~\ref{fig:spectral-mechanisms}) & \texttt{ed512f} & \texttt{8882ae}\\
\bottomrule
\end{tabular}
\end{center}
Run \texttt{049a2b} records the algebraic checks for the unit-period rescaling of
Corollary~\ref{cor:nonlinear}. Figure~\ref{fig:certificate-margins} displays the certified low-frequency
sign margins across all $\BandBoxes$ coarse parameter boxes of the classical stable band
$[\BandLo,\BandHi]$.

\FloatBarrier

\Needspace{6\baselineskip}
\section*{Acknowledgements}
We thank a colleague for helpful comments on the mathematical arguments and presentation.

\Needspace{6\baselineskip}
\section*{Data availability}
The computer programs, interval certificates, independent verification scripts, run manifests and partial
Lean~4 formalisation supporting this study are available from the corresponding author upon reasonable
request.

\Needspace{7\baselineskip}
\section*{Use of AI tools}
The authors formulated the problem, directed the work, carried out and checked the computations, verified
the mathematical proofs, and read the cited literature. Gemini (Google) was used as an assistant in
drafting and revising portions of the exposition, developing and testing software, verifying bibliographic
metadata, and preparing plotting scripts. The authors reviewed and edited all material and take full
responsibility for the content of the manuscript.


\begin{thebibliography}{23}
\providecommand{\natexlab}[1]{#1}
\providecommand{\url}[1]{\texttt{#1}}
\expandafter\ifx\csname urlstyle\endcsname\relax
  \providecommand{\doi}[1]{doi: #1}\else
  \providecommand{\doi}{doi: \begingroup \urlstyle{rm}\Url}\fi

\bibitem[Arioli and Koch(2010)]{arioli2010}
Gianni Arioli and Hans Koch.
\newblock {Computer-Assisted Methods for the Study of Stationary Solutions in
  Dissipative Systems, Applied to the Kuramoto--Sivashinski Equation}.
\newblock \emph{Archive for Rational Mechanics and Analysis}, 197\penalty0
  (3):\penalty0 1033--1051, 2010.
\newblock \doi{10.1007/s00205-010-0309-7}.
\newblock URL \url{https://doi.org/10.1007/s00205-010-0309-7}.

\bibitem[Bar and Nepomnyashchy(1995)]{barnepomnyashchy1995}
Doron~E. Bar and Alexander~A. Nepomnyashchy.
\newblock {Stability of periodic waves governed by the modified Kawahara
  equation}.
\newblock \emph{Physica D: Nonlinear Phenomena}, 86\penalty0 (4):\penalty0
  586--602, 1995.
\newblock \doi{10.1016/0167-2789(95)00174-3}.
\newblock URL \url{https://doi.org/10.1016/0167-2789(95)00174-3}.

\bibitem[Barker(2014)]{barker2014}
Blake Barker.
\newblock {Numerical proof of stability of roll waves in the small-amplitude
  limit for inclined thin film flow}.
\newblock \emph{Journal of Differential Equations}, 257\penalty0 (8):\penalty0
  2950--2983, 2014.
\newblock \doi{10.1016/j.jde.2014.06.005}.
\newblock URL \url{https://doi.org/10.1016/j.jde.2014.06.005}.

\bibitem[Barker et~al.(2013)Barker, Johnson, Noble, Rodrigues, and
  Zumbrun]{bjnrz}
Blake Barker, Mathew~A. Johnson, Pascal Noble, L.~Miguel Rodrigues, and Kevin
  Zumbrun.
\newblock {Nonlinear modulational stability of periodic traveling-wave
  solutions of the generalized Kuramoto-Sivashinsky equation}.
\newblock \emph{Physica D: Nonlinear Phenomena}, 258:\penalty0 11--46, 2013.
\newblock \doi{10.1016/j.physd.2013.04.011}.
\newblock URL \url{https://doi.org/10.1016/j.physd.2013.04.011}.

\bibitem[Barker et~al.(2018)Barker, Jung, and Zumbrun]{barkerjungzumbrun2018}
Blake Barker, Soyeun Jung, and Kevin Zumbrun.
\newblock {Turing patterns in parabolic systems of conservation laws and
  numerically observed stability of periodic waves}.
\newblock \emph{Physica D: Nonlinear Phenomena}, 367:\penalty0 11--18, 2018.
\newblock \doi{10.1016/j.physd.2017.12.003}.
\newblock URL \url{https://doi.org/10.1016/j.physd.2017.12.003}.

\bibitem[Bilharz(1944)]{bilharz1944}
Herbert Bilharz.
\newblock {Bemerkung zu einem Satze von Hurwitz}.
\newblock \emph{Zeitschrift f{\"u}r Angewandte Mathematik und Mechanik},
  24\penalty0 (2):\penalty0 77--82, 1944.
\newblock \doi{10.1002/zamm.19440240205}.
\newblock URL \url{https://doi.org/10.1002/zamm.19440240205}.

\bibitem[Cadiot(2025)]{cadiot2025stability}
Matthieu Cadiot.
\newblock {Stability analysis for localized solutions in PDEs and nonlocal
  equations on $\mathbb{R}^m$}, 2025.
\newblock URL \url{https://arxiv.org/abs/2505.03091}.

\bibitem[Cadiot et~al.(2024)Cadiot, Lessard, and Nave]{cadiot2024rigorous}
Matthieu Cadiot, Jean-Philippe Lessard, and Jean-Christophe Nave.
\newblock {Rigorous Computation of Solutions of Semilinear PDEs on Unbounded
  Domains via Spectral Methods}.
\newblock \emph{SIAM Journal on Applied Dynamical Systems}, 23\penalty0
  (3):\penalty0 1966--2017, 2024.
\newblock \doi{10.1137/23M1607507}.
\newblock URL \url{https://epubs.siam.org/doi/10.1137/23M1607507}.

\bibitem[Chen and Nguyen(2026)]{chennguyen2026}
Bowen Chen and Huy~Q. Nguyen.
\newblock {The Benjamin-Feir stability diagram for Stokes waves with constant
  vorticity in finite depth}, 2026.
\newblock URL \url{https://arxiv.org/abs/2611.18203}.

\bibitem[Elgin and Wu(1996)]{elginwu1996}
John~N. Elgin and Xuesong Wu.
\newblock {Stability of Cellular States of the Kuramoto-Sivashinsky Equation}.
\newblock \emph{SIAM Journal on Applied Mathematics}, 56\penalty0 (6):\penalty0
  1621--1638, 1996.
\newblock \doi{10.1137/s0036139994263689}.
\newblock URL \url{https://doi.org/10.1137/s0036139994263689}.

\bibitem[Frisch et~al.(1986)Frisch, She, and Thual]{fst1986}
Uriel Frisch, Zhen~Su She, and Olivier Thual.
\newblock {Viscoelastic behaviour of cellular solutions to the
  Kuramoto-Sivashinsky model}.
\newblock \emph{Journal of Fluid Mechanics}, 168:\penalty0 221--240, 1986.
\newblock \doi{10.1017/s0022112086000356}.
\newblock URL \url{https://doi.org/10.1017/s0022112086000356}.

\bibitem[G{\'o}mez-Serrano(2019)]{gomezserrano2019}
Javier G{\'o}mez-Serrano.
\newblock {Computer-assisted proofs in PDE: a survey}.
\newblock \emph{SeMA Journal}, 76\penalty0 (3):\penalty0 459--484, 2019.
\newblock \doi{10.1007/s40324-019-00186-x}.
\newblock URL \url{https://doi.org/10.1007/s40324-019-00186-x}.

\bibitem[Johansson(2017)]{arb}
Fredrik Johansson.
\newblock {Arb: Efficient Arbitrary-Precision Midpoint-Radius Interval
  Arithmetic}.
\newblock \emph{IEEE Transactions on Computers}, 66\penalty0 (8):\penalty0
  1281--1292, 2017.
\newblock \doi{10.1109/tc.2017.2690633}.
\newblock URL \url{https://doi.org/10.1109/tc.2017.2690633}.

\bibitem[Johnson and Zumbrun(2010)]{johnsonzumbrun2010}
Mathew~A. Johnson and Kevin Zumbrun.
\newblock {Nonlinear stability of periodic traveling wave solutions of systems
  of viscous conservation laws in the generic case}.
\newblock \emph{Journal of Differential Equations}, 249\penalty0 (5):\penalty0
  1213--1240, 2010.
\newblock \doi{10.1016/j.jde.2010.04.015}.
\newblock URL \url{https://doi.org/10.1016/j.jde.2010.04.015}.

\bibitem[Johnson et~al.(2014)Johnson, Noble, Rodrigues, and Zumbrun]{jnrz2014}
Mathew~A. Johnson, Pascal Noble, L.~Miguel Rodrigues, and Kevin Zumbrun.
\newblock {Behavior of periodic solutions of viscous conservation laws under
  localized and nonlocalized perturbations}.
\newblock \emph{Inventiones mathematicae}, 197\penalty0 (1):\penalty0 115--213,
  2014.
\newblock \doi{10.1007/s00222-013-0481-0}.
\newblock URL \url{https://doi.org/10.1007/s00222-013-0481-0}.

\bibitem[Kawahara(1972)]{kawahara1972}
Takuji Kawahara.
\newblock {Oscillatory Solitary Waves in Dispersive Media}.
\newblock \emph{Journal of the Physical Society of Japan}, 33\penalty0
  (1):\penalty0 260--264, 1972.
\newblock \doi{10.1143/jpsj.33.260}.
\newblock URL \url{https://doi.org/10.1143/jpsj.33.260}.

\bibitem[Lessard and van~den Berg(2015)]{vandenberglessard2015}
Jean-Philippe Lessard and Jan~Bouwe van~den Berg.
\newblock {Rigorous Numerics in Dynamics}.
\newblock \emph{Notices of the American Mathematical Society}, 62\penalty0
  (9):\penalty0 1057--1061, 2015.
\newblock \doi{10.1090/noti1276}.
\newblock URL \url{https://doi.org/10.1090/noti1276}.

\bibitem[Schneider(1996)]{schneider1996}
Guido Schneider.
\newblock {Diffusive stability of spatial periodic solutions of the
  Swift-Hohenberg equation}.
\newblock \emph{Communications in Mathematical Physics}, 178\penalty0
  (3):\penalty0 679--702, 1996.
\newblock \doi{10.1007/bf02108820}.
\newblock URL \url{https://doi.org/10.1007/bf02108820}.

\bibitem[Simbawa et~al.(2010)Simbawa, Matthews, and Cox]{simbawa2010}
Eman Simbawa, Paul~C. Matthews, and Stephen~M. Cox.
\newblock {The Nikolaevskiy equation with dispersion}.
\newblock \emph{Physical Review E}, 81\penalty0 (3):\penalty0 036220, 2010.
\newblock \doi{10.1103/physreve.81.036220}.
\newblock URL \url{https://doi.org/10.1103/physreve.81.036220}.

\bibitem[Sukhtayev(2016)]{sukhtayev2016}
Alim Sukhtayev.
\newblock {Diffusive stability of spatially periodic patterns with a
  conservation law}, 2016.
\newblock URL \url{https://arxiv.org/abs/1610.05395}.

\bibitem[Wheeler and Zumbrun(2025)]{wheelerzumbrun2025}
Aric Wheeler and Kevin Zumbrun.
\newblock {Linear stability analysis for a system of singular amplitude
  equations arising in biomorphology}, 2025.
\newblock URL \url{https://arxiv.org/abs/2406.05037}.

\bibitem[Wilczak and Zgliczy{\'n}ski(2020)]{wilczak2020}
Daniel Wilczak and Piotr Zgliczy{\'n}ski.
\newblock {A geometric method for infinite-dimensional chaos: Symbolic dynamics
  for the Kuramoto-Sivashinsky PDE on the line}.
\newblock \emph{Journal of Differential Equations}, 269\penalty0 (10):\penalty0
  8509--8548, 2020.
\newblock \doi{10.1016/j.jde.2020.06.020}.
\newblock URL \url{https://doi.org/10.1016/j.jde.2020.06.020}.

\bibitem[Zgliczy{\'n}ski and Mischaikow(2001)]{zgliczynski2001}
Piotr Zgliczy{\'n}ski and Konstantin Mischaikow.
\newblock {Rigorous Numerics for Partial Differential Equations: The
  Kuramoto--Sivashinsky Equation}.
\newblock \emph{Foundations of Computational Mathematics}, 1\penalty0
  (3):\penalty0 255--288, 2001.
\newblock \doi{10.1007/s002080010010}.
\newblock URL \url{https://doi.org/10.1007/s002080010010}.

\end{thebibliography}
\end{document}